\documentclass{amsart}
\usepackage{amsmath, amscd, amssymb, amsthm}
\usepackage{bbm}
\usepackage{latexsym}
\usepackage{amsfonts}
\usepackage{graphicx}
\usepackage[all,cmtip]{xy}
\usepackage{xcolor}

\usepackage[colorlinks,linkcolor=blue,breaklinks=blue,urlcolor=blue,citecolor=blue,anchorcolor=blue,pagebackref]{hyperref}%
\usepackage{geometry}
\newtheorem{theorem}{Theorem}[section]
\newtheorem{lemma}{Lemma}[section]
\newtheorem{corollary}[theorem]{Corollary}
\newtheorem{remark}{Remark}[section]
\newtheorem{proposition}{Proposition}[section]

\newcommand{\ii}{\mathrm{i}}

\renewcommand*\backref[1]{}
\renewcommand*\backrefalt[4]{ \ifcase #1 \or (cited on page #2) \else (cited on pages #2) \fi}

\newcommand{\be}{\begin{equation}}
\newcommand{\ee}{\end{equation}}
\newcommand{\bea}{\begin{eqnarray}}
\newcommand{\eea}{\end{eqnarray}}

\def\XXint#1#2#3{{\setbox0=\hbox{$#1{#2#3}{\int}$ }
\vcenter{\hbox{$#2#3$ }}\kern-.6\wd0}}

\begin{document}

\title[Geometric Bott--Chern formality and geometrically formal K\"ahler metrics]{GEOMETRIC BOTT--CHERN FORMALITY AND GEOMETRICALLY FORMAL K\"AHLER METRICS}

\author{Yuqin Guo}
\address{Yuqin Guo. School of Mathematical Sciences, Chongqing Normal University, Chongqing 401331, China}
\email{{1942747285@qq.com}}

\author{Fangyang Zheng}
\address{Fangyang Zheng. School of Mathematical Sciences, Chongqing Normal University, Chongqing 401331, China}
\email{{20190045@cqnu.edu.cn; franciszheng@yahoo.com}}\thanks{Zheng is the corresponding author and is partially supported by National Natural Science Foundation of China with the grant No. 12471039 and 12626201.}

\subjclass[2010]{53C55}
\keywords{Bott--Chern cohomology; geometric formality; pseudoeffective cone; Fujiki class; blow-up; Gauduchon metric.}

\begin{abstract}
Let $g$ be a Hermitian metric on a compact complex $n$-fold. Assume that the $n$th power of every real Bott--Chern harmonic $(1,1)$-form is Bott--Chern harmonic. We prove that the harmonic representative of every big real Bott--Chern $(1,1)$-class is a K\"ahler form. In Fujiki's class $\mathcal C$, this implies that the manifold is K\"ahler and that the pseudoeffective cone equals the nef cone.

Assume $g$ is geometrically Bott--Chern formal on a manifold in $\mathcal C$. Then each K\"ahler class gives a geometrically formal K\"ahler metric. Its complex de Rham harmonic forms are exactly the sums of the Bott--Chern harmonic forms for $g$. The original metric $g$ is ABC-geometrically formal if and only if it is K\"ahler and geometrically formal. On a complex torus, geometric Bott--Chern formality already forces $g$ to be flat K\"ahler.

The top-power condition excludes blow-ups of compact K\"ahler manifolds along smooth centres of codimension at least two. It also gives restrictions on reduced fibres and targets of holomorphic maps. For compact K\"ahler manifolds with the Hodge numbers of projective space, geometrically Bott--Chern formal metrics are parametrized by positive $(1,1)$-forms whose powers are $\partial\bar\partial$-closed. In complex dimension two, the parameters are Gauduchon forms. This construction and products give, in every complex dimension at least two, a non-K\"ahler geometrically Bott--Chern formal metric with a Bott--Chern harmonic $(1,1)$-form of nonconstant norm.
\end{abstract}

\maketitle

\tableofcontents

\markleft{Yuqin Guo and Fangyang Zheng}
\markright{Geometric Bott--Chern formality and geometrically formal K\"ahler metrics}

\section{Introduction and main results}
Let $(M^n,J,g)$ be a compact Hermitian manifold. Its fundamental form is $\omega(X,Y)=g(JX,Y)$. Then $g$ is K\"ahler if and only if $d\omega=0$. Recent work on K\"ahlerity follows three main lines: curvature tensors, special Hermitian metrics, and symplectic structures, represented by the constant holomorphic sectional curvature conjecture, the Fino--Vezzoni conjecture, and the Streets--Tian conjecture, respectively. Related results can be found in \cite{balas, balasgauduchon, brodertang, chenchennie, chenli, chenzhengbtp, chenzhengparallel, chenzhengstreets, freibertbalanced, huangwan, khanyangzheng, tangkahler, tangreal, wang, wangzhengfour, wangzhengall, yangzheng, zheng, zhouzheng}, \cite{cao2024fino, fino2019astheno, fu2010nonkahler, latorre2017nonkahler, otiman2022special, zhao2019complex, sferruzza2023cohomological, streets2013regularity, fino2009survey, apostolov}, and \cite{BD, AT, CT, DP, GN, Huy, Kotschick, KT, MS, Nagy, OP, PSZ, Sch, S, ST, Vai, WYZ, Yau, streets-tian-pluriclosed-2010, donaldson2006twoforms, chiose2014obstructions, verbitsky2014rational, yangzheng2018curvature, jostyau1993nonlinear, guo2026streets, cao2026streets, cao2024fino, fino2019astheno, fu2010nonkahler, latorre2017nonkahler, otiman2022special, zhao2019complex, sferruzza2023cohomological, streets2013regularity, fino2009survey, apostolov}.

We study when the harmonic forms associated with the volume form satisfy good algebraic properties, and whether this forces the metric or the manifold to be K\"ahler. A Riemannian metric is geometrically formal if the wedge product of any two de Rham harmonic forms is harmonic. Let $d_g^*$ denote the $L^2(g)$-adjoint of $d$, and set
\[
\mathcal H_d^k(M,g)
=\{u\in\Omega^k(M;\mathbb R)\mid (dd_g^*+d_g^*d)u=0\},
\]
where $\Omega^k(M;\mathbb R)$ is the space of smooth real $k$-forms. Let $\mathcal H_{\mathrm{dR}}^k(M,g;\mathbb C)$ denote the complexification of $\mathcal H_d^k(M,g)$. Thus $g$ is a geometrically formal K\"ahler metric if $d\omega=0$ and
\[
\mathcal H_d^k(M,g)\wedge\mathcal H_d^\ell(M,g)
\subseteq\mathcal H_d^{k+\ell}(M,g)
\qquad\text{for all } k,\ell.
\]
Kotschick \cite{Kotschick} proved topological restrictions for manifolds that admit geometrically formal Riemannian metrics. Huybrechts \cite{Huy} connected the harmonicity of top powers of $(1,1)$-forms to the K\"ahler cone. Nagy \cite{Nagy} studied products and lengths of harmonic forms in K\"ahler geometry. For a Hermitian metric, Bott--Chern harmonic forms and Aeppli harmonic forms offer two related approaches to studying this question.

Angella and Tomassini \cite{AT} introduced geometric Bott--Chern formality. Let $H_{BC}^{p,q}(M,g)$ denote the space of Bott--Chern harmonic forms of bidegree $(p,q)$, as specified by \eqref{eq:bc}. We call $g$ \emph{BC-formal} if
\[
H_{BC}^{p,q}(M,g)\wedge H_{BC}^{r,s}(M,g)
\subseteq H_{BC}^{p+r,q+s}(M,g)
\qquad\text{for all } p,q,r,s.
\]
Milivojevi\'c and Stelzig \cite[Definition~4.5]{MS} studied geometric ABC-formality in the setting of bigraded formality. Let $H_A^{p,q}(M,g)$ denote the space of Aeppli harmonic forms of type $(p,q)$, as characterized by \eqref{eq:a}, and define
\[
\mathcal S_g^{p,q}=H_{BC}^{p,q}(M,g)+H_A^{p,q}(M,g)
\subseteq\mathcal A^{p,q}(M).
\]
Write $\mathcal S_g=\bigoplus_{p,q}\mathcal S_g^{p,q}$. We call $g$ \emph{ABC-formal} if, for all $p,q,r,s$,
\[
\begin{aligned}
\partial\mathcal S_g^{p,q} &\subseteq \mathcal S_g^{p+1,q},\\
\bar\partial\mathcal S_g^{p,q} &\subseteq \mathcal S_g^{p,q+1},\\
\mathcal S_g^{p,q}\wedge\mathcal S_g^{r,s}
&\subseteq \mathcal S_g^{p+r,q+s}.
\end{aligned}
\]

Sferruzza and Tomassini \cite{ST} studide these two conditions and their topological consequences. Following \cite[Definition~4]{ST}, a BC-formal metric is called \emph{BC(CN)-formal} if every Bott--Chern harmonic form of pure type has constant pointwise norm. On every compact Hermitian manifold, the implications
\[
 \text{ABC-formal}\ \Longrightarrow\ \text{BC(CN)-formal}\
 \Longrightarrow\ \text{BC-formal}\
 \Longrightarrow\ \text{top-power condition~\eqref{eq:top}}
\]
are valid. The first implication is a consequence of \cite[Remark~4.8]{MS} and \cite[Proposition~6 and Remark~1]{ST}; the last follows by repeated multiplication.

Unless otherwise stated, all manifolds are connected and have empty boundary. We denote by $n\ge1$ the complex dimension of the ambient complex manifold, and by $h^{p,q}(M)$ its Dolbeault numbers. A real Bott--Chern $(1,1)$-class is \emph{big} if it contains a K\"ahler current. The big cone is the set of big classes, while the K\"ahler cone is the set of classes containing a smooth K\"ahler form. A compact complex manifold lies in Fujiki's class $\mathcal C$ if it is bimeromorphic to a compact K\"ahler manifold, or equivalently, if it admits a K\"ahler current \cite{DP}.

The first result relies only on top powers of real Bott--Chern harmonic $(1,1)$-forms. The maximum principle yields positivity at a single point, and the harmonicity of the top power then propagates this positivity over $M$.

\begin{theorem}\label{thm:big}
Let $(M^n,J,g)$ be a compact Hermitian manifold. Assume that for every real $\alpha\in H_{BC}^{1,1}(M,g)$,
\begin{equation}\label{eq:top}
\alpha^n\in H_{BC}^{n,n}(M,g).
\end{equation}
Then the harmonic representative of every big Bott--Chern $(1,1)$-class is a K\"ahler form. If $M\in\mathcal C$, then $M$ is K\"ahler and its big cone coincides with its K\"ahler cone.
\end{theorem}
When the metric is K\"ahler, condition \eqref{eq:top} is precisely the condition examined by Huybrechts \cite[Propositions~2.3 and~3.2]{Huy}. On a manifold in $\mathcal C$, this condition implies that the pseudoeffective cone and the nef cone coincide (Corollary~\ref{cor:psefC}).

If $M\in\mathcal C$ and $g$ is BC-formal, then Theorem~\ref{thm:formal-kahler} yields more. For each K\"ahler class $b$, its Bott--Chern harmonic representative $H_g(b)$ with respect to $g$ determines a geometrically formal K\"ahler metric. The proof transfers the Lefschetz decomposition from cohomology to forms. The following theorem concerns the original metric $g$.

\begin{theorem}\label{thm:main}
Let $M$ be a compact complex manifold in Fujiki's class $\mathcal C$. A Hermitian metric $g$ on $M$ is ABC-geometrically formal if and only if it is K\"ahler and geometrically formal in the Riemannian sense.
\end{theorem}

Theorem~\ref{thm:main} extends \cite[Proposition~15]{S} from compact K\"ahler surfaces to all dimensions in $\mathcal C$. The proof uses a criterion that recovers the fundamental form from positive Bott--Chern harmonic forms. The criterion also applies to invariant metrics on compact homogeneous K\"ahler manifolds.

We next discuss obstructions to BC-formal metrics. Sferruzza and Tomassini \cite[Theorems~4 and~9, Question~1]{ST} rule out BC(CN)-formal metrics on blow-ups of complex tori and geometrically formal K\"ahler metrics on blow-ups of compact K\"ahler manifolds. They ask which geometric formalities survive blow-up. Triple Aeppli--Bott--Chern--Massey products give an obstruction \cite[Theorem~2.4]{AT}. Such a product can be nonzero even under the $\partial\bar\partial$-lemma \cite{ST22}. Placini, Stelzig and Zoller \cite[Theorem~B]{PSZ} construct one on an iterated blow-up of $\mathbb P^3$. Our method uses positivity of harmonic representatives and also applies to maps that are not blow-ups.

\begin{theorem}\label{thm:map}
Let $f:M\to N$ be a surjective generically finite holomorphic map between compact connected complex manifolds of the same dimension. Assume that $N$ is K\"ahler. If $f$ has a positive-dimensional fibre, then $M$ admits no Hermitian metric satisfying the top-power condition. In particular, $M$ admits no geometrically Bott--Chern formal metric.
\end{theorem}

\begin{theorem}\label{thm:blowgeneral}
Let $M$ be any compact complex manifold of dimension n. Let $N\subset M$ be a nonempty compact complex submanifold of pure complex codimension at least two. Then the blow-up $\operatorname{Bl}_NM$ admits neither a BC(CN)-formal metric nor an ABC-formal metric.

If the blow-up satisfies the $\partial\bar\partial$-lemma, then it admits no BC-formal metric. It admits no metric satisfying the top-power condition if the exceptional divisor class has nonzero top self-intersection, or if a pseudoeffective real $(1,1)$-class $a$ on $M$ satisfies $\int_N a^{\dim_{\mathbb C}N}\ne0$. The latter holds when $N$ is a point, with $a^0=1$.
\end{theorem}
The blow-up formula for double complexes \cite{StBl,StDC} makes the hypothesis of the $\partial\bar\partial$-lemma explicit: the $\partial\bar\partial$-lemma holds on $\operatorname{Bl}_N M$ if and only if it holds on $M$ and on every component of $N$.

Inoue surfaces of type $S^+_{N,p,q,r;t}$ with $t\notin\mathbb R$ admit BC-formal metrics but no ABC-formal metric \cite[Proposition~3.2]{AT}, \cite[Proposition~5 and Remark~3]{S}. Our examples distinguish these conditions at the level of individual metrics, even on a fixed K\"ahler manifold that admits ABC-formal metrics. Hence BC-formality alone does not imply the constant-norm condition of \cite[Definition~4]{ST}, thereby addressing the question raised in \cite[Remark~2]{ST}.

\begin{theorem}\label{thm:surfaceintro}
Let $S$ be a compact K\"ahler surface with $h^{1,0}=h^{2,0}=0$ and $h^{1,1}=1$. Its BC-formal Hermitian metrics correspond bijectively to its Gauduchon forms. For a Hermitian metric on $S$, BC(CN)-formality, ABC-formality and the K\"ahler condition are equivalent. Hence $S$ admits BC-formal metrics that are not BC(CN)-formal. For every $n\ge2$, $\mathbb P^2\times\mathbb P^{n-2}$ (with $\mathbb P^0$ a point) admits a non-K\"ahler BC-formal metric with a Bott--Chern harmonic $(1,1)$-form of nonconstant pointwise norm.
\end{theorem}

Section~\ref{sec:cones} establishes the positivity and mapping results, including the obstruction for incidence varieties (Theorem~\ref{thm:flags}). Section~\ref{sec:alg} addresses the two formality questions and rigidity on tori and homogeneous spaces. Section~\ref{sec:conclusions} presents the parametrization in arbitrary dimension (Theorem~\ref{thm:parameterN}), constructs the examples, and examines conformal changes.

\section{Preliminaries}\label{sec:prelim}
Let $(M^{n},J)$ be a compact complex manifold. Let $TM$ be the real tangent bundle. Let $T^{1,0}M$ and $T^{0,1}M$ be the $+\mathrm{i}$ and $-\mathrm{i}$ eigen-subbundles of $TM\otimes_{\mathbb{R}}\mathbb{C}$ with respect to $J$. The bundle $T^{1,0}M$ is the holomorphic tangent bundle. Let $\mathcal{A}^{p,q}(M)$, or simply $\mathcal{A}^{p,q}$, be the space of smooth complex-valued forms of bidegree $(p,q)$. Real forms are invariant under complex conjugation. We denote the real subspace of bidegree $(1,1)$ by $\mathcal{A}^{1,1}_{\mathbb{R}}(M)$. The exterior derivative splits as $d=\partial+\bar{\partial}$. We use the convention $dd^c=\mathrm{i}\partial\bar\partial$. Let $\alpha^k$ denote the $k$-th exterior power of a $2$-form $\alpha$, with $\alpha^0=1$.

Let $\alpha$ be a real $(1,1)$-form. It is positive if $\alpha(U,JU)>0$ for every $U\neq0$, and semipositive if $\alpha(U,JU)\geq0$ for every $U$. Inequalities between forms are applied to their difference. A Hermitian form is a smooth positive real $(1,1)$-form, and is the fundamental form of an associated Hermitian metric. A K\"ahler form is a positive definite, $d$-closed real $(1,1)$-form. If $M$ admits such a form, then $M$ is a K\"ahler manifold.

We use the real Hodge star extended complex linearly and write $dv_g=\omega^n/n!$. Define
\begin{align*}
H_{BC}^{p,q}(M)&=\frac{\ker\partial\cap\ker\bar\partial\cap\mathcal A^{p,q}}{\operatorname{im}(\partial\bar\partial)\cap\mathcal A^{p,q}},\\
H_{\mathrm A}^{p,q}(M)&=\frac{\ker(\partial\bar\partial)\cap\mathcal A^{p,q}}{(\operatorname{im}\partial+\operatorname{im}\bar\partial)\cap\mathcal A^{p,q}}.
\end{align*}
The real Bott--Chern cohomology group of bidegree $(1,1)$ is
\begin{align}
H_{BC}^{1,1}(M,\mathbb{R})
=
\frac{
    \left\{
    \alpha\in \mathcal A_{\mathbb{R}}^{1,1}(M):d\alpha=0
    \right\}
}{
    \left\{
    \sqrt{-1}\partial\bar{\partial}f:
    f\in C^{\infty}(M,\mathbb{R})
    \right\}
}.\label{eq:rbc}
\end{align}
For a Hermitian metric $g$ the harmonic spaces have the following descriptions \cite[\S\S\,2.b--2.c]{Sch}.
\begin{align}
\mathcal{H}_{BC}^{p,q} &= \{u\in\mathcal{A}^{p,q} : \partial u = \bar{\partial} u = (\partial\bar{\partial})^*u=0\}, \label{eq:bc} \\
\mathcal{H}_A^{p,q} &= \{u\in\mathcal{A}^{p,q} : \partial\bar{\partial} u = \partial^*u = \bar{\partial}^*u=0\}. \label{eq:a}
\end{align}
We denote the spaces in \eqref{eq:bc} and \eqref{eq:a} by $H_{BC}^{p,q}(M,g)$ and $H_A^{p,q}(M,g)$, respectively; when $(M,g)$ is suppressed, we use $\mathcal H_{BC}^{p,q}$ and $\mathcal H_A^{p,q}$. The notation $H_{BC}^{p,q}(M)$ and $H_A^{p,q}(M)$ refers to the corresponding cohomology. Every class admits a unique harmonic representative. We write $H_g(a)$ for the representative of a Bott--Chern class $a$. If $u$ is Bott--Chern harmonic and $v=u+\partial\bar{\partial} w$ represents the same class, then
\[
\|v\|_{L^2(g)}^2=\|u\|_{L^2(g)}^2+\|\partial\bar{\partial} w\|_{L^2(g)}^2.
\]
Complex conjugation preserves both harmonic spaces. The complex-linear Hodge star maps $\mathcal H_{BC}^{p,q}$ onto $\mathcal H_{A}^{n-q,n-p}$. Hence a pure-type form $u$ is Bott--Chern harmonic if and only if $du=0$ and $\partial\bar{\partial}(*u)=0$.

The $\partial\bar\partial$-lemma is equivalent to the injectivity, for every $k$, of the natural map $\bigoplus_{p+q=k}H_{BC}^{p,q}(M)\to H_{\mathrm{dR}}^k(M;\mathbb C)$. Equivalently, it is equivalent to the natural maps from Bott--Chern cohomology to Aeppli cohomology being isomorphisms in all bidegrees \cite{ATdd}. When the metric is K\"ahler, the Bott--Chern and Aeppli harmonic forms of type $(p,q)$ coincide with the de Rham harmonic forms of that type \cite[Proposition~2.4 and \S\,2.c]{Sch}.
\begin{lemma}\label{lem:top}
Let $M$ be a compact connected complex manifold. For any Hermitian metric on $M$, $\mathcal H_{BC}^{n,n}=\mathbb C\,dv_g$.
\end{lemma}

\begin{proof}
By Hodge star duality, $\mathcal H_{BC}^{n,n}=*\mathcal H_{A}^{0,0}$. Let $f\in \mathcal H_{A}^{0,0}$. By \eqref{eq:a}, $\partial\bar\partial f=\partial^*f=\bar\partial^*f=0$, so $f$ is pluriharmonic. The maximum principle applied to $\operatorname{Re}f$ and $\operatorname{Im}f$ gives that $f$ is constant. Hence $\mathcal H_{BC}^{n,n}=\mathbb C\,dv_g$.
\end{proof}

\begin{lemma}\label{lem:abc}
An ABC-formal metric is BC(CN)-formal. If $M$ also satisfies the $\partial\bar\partial$-lemma, then the Bott--Chern and Aeppli harmonic spaces for this metric agree in every bidegree, and the metric is geometrically formal in the Riemannian sense.
\end{lemma}
\begin{proof}
We recall the argument of \cite[Remark~4.8]{MS} and \cite[Lemma~1 and Proposition~6]{ST}. Let $b$ be Bott--Chern harmonic and let $a$ be Aeppli harmonic. Since $b$ is Bott--Chern harmonic, $db=0, (\partial\bar\partial)^*b=0$.

If $b+a$ is $d$-closed, then $d(b+a)=0$. Because $db=0$, this gives $da=0$. Since $a$ is Aeppli harmonic, $(\partial\bar\partial)^*a=\bar\partial^*\partial^*a=0$. Therefore $d(b+a)=0, (\partial\bar\partial)^*(b+a)=0$. Hence $b+a$ is Bott--Chern harmonic. The same argument applies to products of Bott--Chern harmonic forms.

Let $u$ be such a product of pure type. Then $*_g\bar u$ is Aeppli harmonic. Hence
\begin{equation}\label{eq:top-form}
u\wedge *_g\bar u=|u|_g^2\,dv_g
\end{equation}
belongs to $\mathcal S_g$ and is closed. By Lemma~\ref{lem:top}, \eqref{eq:top-form} gives that $|u|_g$ is constant. Now assume the $\partial\bar\partial$-lemma. Let $a$ be Aeppli harmonic. By ABC-formality, $\partial a,\ \bar\partial a\in\mathcal S_g$. Since $\partial\bar\partial a=0$, both $\partial a$ and $\bar\partial a$ are $d$-closed. Hence they are Bott--Chern harmonic. They are also $\partial\bar\partial$-exact. Therefore $\partial a=\bar\partial a=0$. This proves $\mathcal H_A^{p,q}\subseteq\mathcal H_{BC}^{p,q}$. Dimension gives equality.

The common spaces consist of $d$-closed and $d_g^*$-closed forms. In total degree $k$, their dimensions sum to $b_k(M)$. Hence they exhaust the complex de Rham harmonic forms for $g$. The common spaces are closed under wedge products. This proves the assertion.
\end{proof}

\section{The positivity of Bott--Chern harmonic forms and geometric applications}\label{sec:cones}
In this section we establish a positivity principle and constant-rank properties for Bott--Chern harmonic forms, and derive restrictions imposed by Bott--Chern formality on the K\"ahler property, cohomological cones, blow-ups, and holomorphic maps.

Fix a Hermitian form $\omega_0$. A class $a=[\theta]\in H_{BC}^{1,1}(M,\mathbb R)$ is called \emph{pseudoeffective} if it contains a closed positive current $T=\theta+dd^c\varphi$, where $\varphi$ is quasi-plurisubharmonic, i.e., locally the sum of a plurisubharmonic function and a smooth real function. It is called big if one can choose $T$ so that $T\ge\varepsilon\omega_0$ for some $\varepsilon>0$ \cite[Definition~1.1]{BD}. It is called \emph{nef} if for every $\varepsilon>0$ there exists $u_\varepsilon\in C^\infty(M,\mathbb R)$ satisfying
\[
 \theta+dd^c u_\varepsilon\ge -\varepsilon\omega_0.
\]
By compactness, these definitions do not depend on $\omega_0$. For a real $(1,1)$-form we use its complex rank, and we call the numbers of positive, negative and zero eigenvalues its inertia.

\begin{lemma}\label{lem:point}
Let $\alpha$ be a smooth closed real $(1,1)$-form on a compact complex manifold $M$. If its Bott--Chern class contains a positive current, then $\alpha$ is semipositive somewhere. If its Bott--Chern class contains a K\"ahler current, then $\alpha$ is positive definite somewhere.
\end{lemma}
\begin{proof}
For the current appearing in the statement, choose a quasi-plurisubharmonic potential $\varphi$ such that
\begin{equation}\label{eq:proof-point-T}
T:=\alpha+dd^c\varphi\geq\varepsilon\omega_0,
\end{equation}
where $\omega_0$ is a fixed Hermitian form and $\varepsilon\geq0$; if the current is K\"ahler, then $\varepsilon>0$. Since $\varphi$ is upper semicontinuous and $M$ is compact, choose $p\in M$ with $\varphi(p)=\max_M\varphi>-\infty$. In local holomorphic coordinates near $p=0$, the local $\partial\bar\partial$-lemma gives a smooth real function $h$ with $\alpha=dd^c h$. By \eqref{eq:proof-point-T}, $dd^c(h+\varphi)=T\geq\varepsilon\omega_0$. Choose the neighborhood and $c\geq0$ so that $\varepsilon\omega_0\geq c\,dd^c|z|^2$, with $c>0$ if $\varepsilon>0$. Then
\[
dd^c(h+\varphi-c|z|^2)
=T-c\,dd^c|z|^2
\geq\varepsilon\omega_0-c\,dd^c|z|^2
\geq0.
\]
Thus $h+\varphi-c|z|^2$ is plurisubharmonic.

Let $v\in\mathbb C^n$ be a unit vector. The function $\zeta\mapsto(h+\varphi-c|z|^2)(\zeta v)$ is subharmonic, and $(h+\varphi-c|z|^2)(0)=h(0)+\varphi(0)>-\infty$. The submean inequality and $\varphi(rv e^{\ii t})\leq\varphi(0)$ give
\begin{equation}\label{eq:proof-point-submean}
h(0)+\varphi(0)
\leq\frac1{2\pi}\int_0^{2\pi}h(rv e^{\ii t})\,dt+\varphi(0)-cr^2.
\end{equation}
By Taylor expansion of $h$,
\begin{equation}\label{eq:proof-point-taylor}
\sum_{j,k}h_{j\bar k}(0)v_j\bar v_k
=\lim_{r\to0}\frac{\frac1{2\pi}\int_0^{2\pi}h(rv e^{\ii t})\,dt-h(0)}{r^2}.
\end{equation}
From \eqref{eq:proof-point-submean} and \eqref{eq:proof-point-taylor}, $\sum_{j,k}h_{j\bar k}(0)v_j\bar v_k\geq c$. Since $v$ is arbitrary, $\alpha(p)\geq0$; if $c>0$, then $\alpha(p)>0$.
\end{proof}

\begin{proof}[Proof of Theorem~\ref{thm:big}]
Let $\mathfrak a$ be a big real Bott--Chern $(1,1)$-class and let $\alpha\in H_{BC}^{1,1}(M,g)$ be its harmonic representative. Since $\mathfrak a$ is real, $\overline{\alpha}$ also represents $\mathfrak a$. By uniqueness, $\alpha=\overline{\alpha}$, so $\alpha$ is real. By \eqref{eq:bc}, $d\alpha=0$. Since $\mathfrak a$ contains a K\"ahler current, Lemma~\ref{lem:point} gives $p\in M$ with $\alpha_p>0$. By \eqref{eq:top} and Lemma~\ref{lem:top},
\begin{equation}\label{eq:det}
\alpha^n=C\,dv_g,
\qquad
C=\frac{\int_M\alpha^n}{\int_Mdv_g}\in\mathbb R.
\end{equation}
At $p$, both $\alpha_p^n$ and $dv_g(p)$ are positive in the complex orientation, so $C>0$.

Let $\lambda_1(x)\le\cdots\le\lambda_n(x)$ be the ordered eigenvalues of $\alpha_x$ relative to $\omega_x$. In a $g$-unitary frame,
\[
\prod_{j=1}^n\lambda_j(x)=\frac{\alpha^n(x)}{\omega^n(x)}=\frac{C}{n!}>0.
\]
Hence every eigenvalue is nonzero. The ordered eigenvalues vary continuously. Since $M$ is connected, the number of negative eigenvalues is constant. At $p$, $\alpha_p>0$, so all eigenvalues at $p$ are positive. Therefore the number of negative eigenvalues is zero everywhere, and $\alpha>0$ everywhere. Since $d\alpha=0$, $\alpha$ is a K\"ahler form.

If $M\in\mathcal C$, then by \cite[Theorem 0.7]{DP} $M$ has a K\"ahler current, whose Bott--Chern class is big. By the previous part, every big class has a K\"ahler representative. Since every K\"ahler form is a K\"ahler current, the big cone and the K\"ahler cone coincide.
\end{proof}

If $M$ is K\"ahler, the $\partial\bar\partial$-lemma identifies real Bott--Chern $(1,1)$-classes with real de Rham classes of type $(1,1)$. Choosing $\omega_0$ K\"ahler in the definition above then shows that the nef cone coincides with the closure of the K\"ahler cone.

\begin{proposition}\label{prop:cone}
Let $M$ be compact K\"ahler and let $g$ be a Hermitian metric satisfying \eqref{eq:top}. Fix a K\"ahler class $b$. The following statements hold.
\begin{enumerate}
\item For every real $(1,1)$-class $a$, the eigenvalues of $H_g(a)$ relative to $H_g(b)$ form a constant multiset on $M$.
\item A class $a$ is nef if and only if $H_g(a)$ is semipositive. In that case its rank is constant and equals
\[
\nu(a)=\max\{0\leq k\leq n:\ \int_M a^k b^{n-k}>0\}.
\]
\item A nef class with positive top self-intersection is K\"ahler. The K\"ahler cone is the connected component containing $b$ of the set $\{a:\int_M a^n>0\}$.
\end{enumerate}
\end{proposition}
\begin{proof}
By Theorem~\ref{thm:big}, $H_g(b)$ is K\"ahler. Since $H_g$ is linear over real constants, $H_g(a)+tH_g(b)=H_g(a+tb)$ is harmonic for every real $t$. By \eqref{eq:top} and Lemma~\ref{lem:top},
\begin{equation}\label{eq:polynomial}
\frac{(H_g(a)+tH_g(b))^n}{H_g(b)^n}
=
\frac{\int_M(a+tb)^n}{\int_M b^n}.
\end{equation}
Diagonalize $H_g(a)$ with respect to $H_g(b)$, with real eigenvalues $\lambda_1,\dots,\lambda_n$. In an $H_g(b)$-unitary frame,
\[
\frac{(H_g(a)+tH_g(b))^n}{H_g(b)^n}=\prod_{j=1}^n(t+\lambda_j).
\]
The right-hand side of \eqref{eq:polynomial} is independent of $x\in M$. The roots, counted with multiplicity, are $-\lambda_1(x),\ldots,-\lambda_n(x)$. This proves~(i).

If $a$ is nef, then $a+\delta b$ is K\"ahler for every $\delta>0$. By Theorem~\ref{thm:big}, $H_g(a)+\delta H_g(b)>0$. Letting $\delta\to0^+$ gives $H_g(a)\ge0$. Conversely, if $H_g(a)\ge0$ and $H_g(b)>0$, then $H_g(a)+\delta H_g(b)>0$, so $a+\delta b$ is K\"ahler; letting $\delta\to0^+$ gives that $a$ is nef. Hence $a$ is nef if and only if $H_g(a)\ge0$.

The rank $r$ equals the number of nonzero eigenvalues and is constant. For nef $a$, the rank description of semipositive forms gives that $H_g(a)^k\wedge H_g(b)^{n-k}$ is strictly positive for $0\le k\le r$ and vanishes for $k>r$. Integrating gives the formula for $\nu(a)$. A nef class with $\int_Ma^n>0$ has a positive definite representative.

Since $\int_M b^n>0$, let $\mathcal U$ be the connected component of $\{a:\int_Ma^n>0\}$ containing $b$. For $a\in\mathcal U$, \eqref{eq:polynomial} at $t=0$ gives
\[
\frac{H_g(a)^n}{H_g(b)^n}=\frac{\int_Ma^n}{\int_Mb^n}>0.
\]
Fix $p\in M$. For $a\in\mathcal U$, no eigenvalue of $H_g(a)_p$ vanishes. Hence the inertia of $H_g(a)_p$ is locally constant in $a$. Thus it is constant on $\mathcal U$ and $\operatorname{inertia}(H_g(a)_p)=\operatorname{inertia}(H_g(b)_p)$. Since $p$ is arbitrary, $H_g(a)>0$ on $M$. Therefore every class in $\mathcal U$ is K\"ahler.

Conversely, the K\"ahler cone is convex and contains $b$. Every class $c$ in the K\"ahler cone satisfies $\int_M c^n>0$.
Hence the K\"ahler cone lies in $\mathcal U$. Therefore $\mathcal U$ is the K\"ahler cone.
\end{proof}

Part~(iii) generalizes the cone criterion of \cite[Proposition~3.2]{Huy} to the setting of a Hermitian background metric. In the general numerical characterization of Demailly and P\u{a}un \cite{DP}, positivity is tested on all irreducible analytic subvarieties. Under \eqref{eq:top}, it is sufficient to use the top intersection on $M$ and to specify the component containing $b$. For related results concerning semipositive representatives of boundary classes under curvature assumptions, see Wu, Yau and Zheng \cite{WYZ}, Zhang \cite{Zhang}, and Chau and Tam \cite{CT}.

Set $\kappa=H_g(b)$ and let $g_\kappa$ denote the K\"ahler metric with fundamental form $\kappa$. For every real $(1,1)$-class $a$, $H_g(a)$ is also its $g_\kappa$-harmonic de Rham representative. The coefficient of $t^{n-1}$ in \eqref{eq:polynomial} is $\Lambda_{H_g(b)}H_g(a)$, and it is constant. Since $\partial H_g(a)=\bar\partial H_g(a)=0$, the K\"ahler identities give $\partial_{H_g(b)}^*H_g(a)=\bar\partial_{H_g(b)}^*H_g(a)=0$. This extends \cite[Proposition 2.3]{Huy}.

Consequently, the real Bott--Chern harmonic $(1,1)$-forms associated with $g_\kappa$ are precisely the forms $H_g(a)$; moreover, setting $t=0$ in \eqref{eq:polynomial} yields \eqref{eq:top} for $g_\kappa$. A constant-rank real distribution is a vector subbundle of $TM$. It is $J$-invariant if $J$ preserves each fibre, and integrable if tangent to the leaves of a foliation. The kernel of a two-form consists of tangent vectors whose contraction into it vanishes.

\begin{corollary}\label{cor:foliation}
Under the hypotheses of Proposition~\ref{prop:cone}, every nef class has a smooth representative whose kernel defines a $J$-invariant integrable real distribution of constant rank.
\end{corollary}
\begin{proof}
Take a harmonic representative $\alpha\ge0$. By Proposition~\ref{prop:cone}, $\ker\alpha$ is a smooth $J$-invariant subbundle of $TM$ of constant rank. Let $U,V$ be sections of $\ker\alpha$. Then $\iota_U\alpha=\iota_V\alpha=0$. Since $d\alpha=0$, Cartan's formula gives
\[
\mathcal L_U\alpha=d(\iota_U\alpha)+\iota_Ud\alpha=0.
\]
Hence
\[
\iota_{[U,V]}\alpha=\mathcal L_U(\iota_V\alpha)-\iota_V\mathcal L_U\alpha=0,
\]
so $[U,V]$ is a section of $\ker\alpha$. Thus $\ker\alpha$ is involutive. Since it has constant rank, Frobenius' theorem makes it integrable. Its leaves are immersed complex submanifolds because $\ker\alpha$ is $J$-invariant.
\end{proof}

\begin{lemma}\label{lem:eval}
If $M$ satisfies the $\partial\bar\partial$-lemma and $g$ is BC-formal, the point evaluation $u\mapsto u_x$ on each $\mathcal{H}_{BC}^{p,q}$ is injective for every $x\in M$.
\end{lemma}
\begin{proof}
By the $\partial\bar\partial$-lemma, the natural map $H_{BC}^{n-p,n-q}(M)\to H_A^{n-p,n-q}(M)$ is an isomorphism. Bott--Chern--Aeppli duality \cite[\S\,2.c]{Sch} consequently implies that the integration pairing
\[
 H_{BC}^{p,q}(M)\times H_{BC}^{n-p,n-q}(M)\longrightarrow\mathbb C,
 \qquad ([u],[v])\longmapsto\int_M u\wedge v
\]
is perfect. This nondegeneracy likewise characterizes the $\partial\bar\partial$-lemma \cite{AnTa}.

Take a nonzero $u\in\mathcal H^{p,q}_{\mathrm{BC}}$. Choose a class pairing nontrivially with the class of $u$, and let $v\in\mathcal H^{n-p,n-q}_{\mathrm{BC}}$ be its harmonic representative. Then $\int_Mu\wedge v\neq0$. The form $u\wedge v$ is a closed $(n,n)$-form. By formality and Lemma~\ref{lem:top},
\begin{equation}\label{eq:proof-eval-cdv}
u\wedge v=c\,dv_g.
\end{equation}
Since $\int_Mu\wedge v\neq0$, we have $c\neq0$. If $u(x_0)=0$ for some $x_0$, then $(u\wedge v)(x_0)=0$, contradicting \eqref{eq:proof-eval-cdv}. Hence $u$ is nowhere zero.
\end{proof}

\begin{proposition}\label{prop:psef}
Let $(M,J,g)$ be compact Hermitian. Suppose one of the following holds:
\begin{enumerate}
\item $g$ satisfies \eqref{eq:top} and $M$ admits a K\"ahler metric;
\item $g$ is BC-formal and $M$ satisfies the $\partial\bar\partial$-lemma;
\item $g$ is BC(CN)-formal.
\end{enumerate}
Then every real Bott--Chern harmonic $(1,1)$-form has constant rank and constant inertia. For $a\in H_{BC}^{1,1}(M,\mathbb R)$, the following are equivalent:
\[
a\text{ is pseudoeffective},\qquad a\text{ is nef},\qquad H_g(a)\geq0.
\]
In particular, every effective divisor class has nonnegative degree on every compact irreducible complex curve.
\end{proposition}
\begin{proof}
In case (i), $g$ satisfies \eqref{eq:top} and $M$ admits a K\"ahler metric. Proposition~\ref{prop:cone} gives constant rank and constant inertia.

In cases (ii) and (iii), every power $H_g(a)^k$ is harmonic. Each power is either identically zero or nowhere zero: in case (ii) by Lemma~\ref{lem:eval}, in case (iii) by the constant norm. Hence $H_g(a)$ has constant rank. Its real eigenvalues vary continuously, so its inertia is constant. In case (iii), let $\lambda_1\le\cdots\le\lambda_n$ be the eigenvalues of $H_g(a)$ with respect to $\omega$. Expand in a $g$-orthonormal $J$-adapted frame that diagonalizes $H_g(a)$. This gives
\begin{equation}\tag{N}\label{eq:norm}
\frac{|H_g(a)^k|_g^2}{(k!)^2}
=\sum_{1\leq j_1<\cdots<j_k\leq n}\lambda_{j_1}^2\cdots\lambda_{j_k}^2,
\qquad 1\leq k\leq n.
\end{equation}
These constant elementary symmetric polynomials determine the multiset of absolute eigenvalues. The ordered eigenvalues are continuous and lie in a fixed finite set. Since the parameter space is connected, the signed eigenvalues are constant.

Pseudoeffectivity gives a point where $H_g(a)$ is semipositive, by Lemma~\ref{lem:point}. Suppose $a$ is nef. Fix a Hermitian form $\omega_0$. Choose smooth real functions $u_j$ such that
\begin{equation}\label{eq:proof-psef-nef-approx}
H_g(a)+dd^c u_j\geq -j^{-1}\omega_0.
\end{equation}
At a maximum $p_j$ of $u_j$, \eqref{eq:proof-psef-nef-approx} gives
\begin{equation}\label{eq:proof-psef-max}
H_g(a)(p_j)\geq -j^{-1}\omega_0(p_j).
\end{equation}
By compactness, a subsequence converges to a point of semipositivity. Since the inertia is constant, one semipositive point forces semipositivity everywhere. Thus the class has a smooth closed semipositive representative, and is both nef and pseudoeffective.

The integration current of an effective divisor makes its class pseudoeffective. Integrating the semipositive harmonic representative over a curve gives a nonnegative degree.
\end{proof}

\begin{corollary}\label{cor:psefC}
Write $\operatorname{Psef}(M)$, $Nef(M)$, $Big(M)$ and $\mathcal K_M$ for the pseudoeffective, nef, big and K\"ahler cones. If $M\in\mathcal C$ and $g$ satisfies \eqref{eq:top}, then
\[
\operatorname{Psef}(M)=Nef(M),\qquad Big(M)=\mathcal K_M.
\]
Every pseudoeffective class has a semipositive representative of constant rank. At every point $p$, the nef cone is the inverse image of the cone of semipositive Hermitian forms under $a\mapsto H_g(a)_p$, and this map is injective.
\end{corollary}
\begin{proof}
Apply Theorem~\ref{thm:big} and Proposition~\ref{prop:psef}. Fix a K\"ahler class $b$. By Theorem~\ref{thm:big}, $H_g(b)$ is a K\"ahler form. By Proposition~\ref{prop:psef}, every real Bott--Chern harmonic $(1,1)$-form has constant inertia.

The eigenvalue identity \eqref{eq:polynomial} controls the eigenvalues of $H_g(a)$ relative to $H_g(b)$. Its right-hand side is independent of $x\in M$, so
\begin{equation}\label{eq:eigen-multiset-const}
\{\lambda_1(x),\dots,\lambda_n(x)\}=\{\lambda_1,\dots,\lambda_n\}
\qquad (x\in M).
\end{equation}
If $H_g(a)_p=0$ at some point $p$, then all eigenvalues vanish at $p$. By \eqref{eq:eigen-multiset-const}, all eigenvalues vanish everywhere, so $H_g(a)=0$ on $M$ and $a=0$.

By Proposition~\ref{prop:psef},
\[
a\text{ is pseudoeffective}
\Longleftrightarrow
a\text{ is nef}
\Longleftrightarrow
H_g(a)\ge0.
\]
By \eqref{eq:eigen-multiset-const}, the sign pattern of $H_g(a)$ is constant on $M$, so
\[
\operatorname{Psef}(M)=\{a:H_g(a)_p\ge0\}.
\]
\end{proof}

\begin{proposition}\label{prop:nonzerotop}
Assume $g$ satisfies \eqref{eq:top}. Let $a$ be a pseudoeffective or nef real Bott--Chern $(1,1)$-class. If $\int_M a^n\neq0$, then its Bott--Chern harmonic representative for $g$ is a K\"ahler form. In particular, $\int_M a^n>0$.
\end{proposition}
\begin{proof}
Let $\alpha$ be the harmonic representative of $a$. If $[\alpha]$ is pseudoeffective, Lemma~\ref{lem:point} gives a point $p\in M$ with $\alpha(p)\ge0$. If $[\alpha]$ is nef, the maximum argument in \eqref{eq:proof-psef-nef-approx}--\eqref{eq:proof-psef-max} gives such a point $p\in M$, with no constant-rank assumption. By \eqref{eq:top} and Lemma~\ref{lem:top}, $\alpha^n=C\,dv_g$. Integrating gives $C=\int_M\alpha^n/\int_Mdv_g$. Since $\int_M a^n\ne0$, we have $C\ne0$. Hence $\alpha^n$ is nowhere zero, and $\alpha$ is nondegenerate everywhere.

At $p$, $\alpha(p)\ge0$ and $\alpha(p)$ is nondegenerate, so $\alpha(p)>0$. The inertia of the everywhere nondegenerate form $\alpha$ is locally constant, hence constant on the connected manifold $M$. Since $\alpha(p)>0$, we get $\alpha>0$ everywhere. Since $d\alpha=0$, $\alpha$ is a K\"ahler form, and $a$ is K\"ahler. In particular, $\int_M a^n=\int_M\alpha^n>0$.
\end{proof}

\begin{proof}[Proof of Theorem~\ref{thm:blowgeneral}]
Let $\pi:Z=\operatorname{Bl}_N M\to M$ be the blow-up, with exceptional divisor $E=\pi^{-1}(N)$. Then $E=\mathbb P(N_{N/M})$, where $N_{N/M}$ is the normal bundle of $N$ in $M$. The divisor $E$ is effective. Write $e=c_1^{BC}(\mathcal O(E))$. Its integration current represents $e$, so
\begin{equation}\label{eq:blow-e-psef}
e\text{ is pseudoeffective}.
\end{equation}

Take a projective line $\ell\simeq\mathbb P^1$ in a fibre of $E\to N$. Then $\mathcal O(E)|_\ell\simeq\mathcal O_{\mathbb P^1}(-1)$, so
\begin{equation}\label{eq:blow-negative-degree}
\int_\ell e=-1.
\end{equation}
Equation \eqref{eq:blow-negative-degree} implies that $e$ cannot be represented by any smooth semipositive form. Combining this with \eqref{eq:blow-e-psef}, we see that Proposition~\ref{prop:psef}(iii) excludes BC(CN)-formal metrics on $Z$, while part~(ii) excludes BC-formal metrics provided that $Z$ satisfies the $\partial\bar\partial$-lemma. Indeed, every ABC-formal metric would be BC(CN)-formal \cite[Proposition~6 and Remark~1]{ST}.

If $\int_Z e^n\ne0$, then by \eqref{eq:blow-e-psef} and Proposition~\ref{prop:nonzerotop}, condition \eqref{eq:top} makes $e$ a K\"ahler class, contradicting \eqref{eq:blow-negative-degree}.

Now set $r=\operatorname{codim}_{\mathbb C}(N,M)$ and $d=n-r$. Let $a$ be a pseudoeffective class on $M$ with $\int_N a^d\ne0$; assume first that $N$ is connected. The pullback $\pi^*a$ is pseudoeffective: if $T=\theta+dd^c\varphi\ge0$ represents $a$ and $h$ is a local potential of $\theta$, then $h+\varphi$ is plurisubharmonic, and its pullback $(h+\varphi)\circ\pi$ is plurisubharmonic and locally not identically $-\infty$, so $\pi^*\theta+dd^c(\varphi\circ\pi)$ is a closed positive current. For $t>0$, set
\begin{equation}\label{eq:blow-c_t}
c_t=\pi^*a+t e.
\end{equation}
Then $c_t$ is pseudoeffective.  Let $p:E\to N$ denote the bundle projection and set $\xi=c_1(\mathcal O_E(1))$, where $\mathbb P(N_{N/M})$ parametrizes lines. The normal bundle of $E$ in $Z$ is $\mathcal O_E(-1)$. Hence $e|_E=-\xi$. The coefficient of $t^r$ in $\int_Z c_t^n$ equals $\binom{n}{r}$ times the following intersection number. Use the divisor class of $E$ once. Integrate $\xi^{r-1}$ over the projective fibres. Then we obtain
\begin{equation}\label{eq:blow-coeff}
\int_Z(\pi^*a)^d e^r
 =\int_E p^*((a|_N)^d)\,(-\xi)^{r-1}
 =(-1)^{r-1}\int_N(a|_N)^d\ne0.
\end{equation}
By \eqref{eq:blow-coeff}, the polynomial has a nonzero coefficient. Choose $t>0$ with $\int_Z c_t^n\ne0$.Suppose a metric on $Z$ satisfies \eqref{eq:top}. Then Proposition~\ref{prop:nonzerotop} implies that $c_t$ is a K\"ahler class. Since $\ell$ lies in a fibre of $\pi$, $\pi^*a|_\ell=0$, so by \eqref{eq:blow-c_t} and \eqref{eq:blow-negative-degree},
\[
\int_\ell c_t=-t<0,
\]
a contradiction.

When $N$ is disconnected, select a component $N_0$ such that $\int_{N_0}a^d\ne0$. In the definition of $c_t$, use only the divisor lying over $N_0$, and choose $\ell$ in a fibre over $N_0$. For a point centre take $a=0$. Then $d=0$ and the coefficient of $t^n$ is $(-1)^{n-1}$.
\end{proof}

\begin{proof}[Proof of Theorem~\ref{thm:map}]
Assume $g$ satisfies \eqref{eq:top} and argue by contradiction. Let $f:M\to N$ be the generically finite map, with degree $\deg(f)$. Take a K\"ahler form $\eta$ on $N$. Since $f$ is holomorphic and $\eta$ is closed, $d(f^*\eta)=0$. Since $\eta>0$, $f^*\eta$ is semipositive. By the degree formula,
\begin{equation}\label{eq:map-degree}
\int_M(f^*\eta)^n=\deg(f)\int_N\eta^n.
\end{equation}
The right-hand side is positive, so $\int_Mf^*\eta^n>0$. Thus $f^*\eta$ is a smooth closed semipositive representative of $[f^*\eta]$, and $[f^*\eta]$ is pseudoeffective with nonzero top self-intersection. By Proposition~\ref{prop:nonzerotop}, $H_g([f^*\eta])$ is a K\"ahler form. In particular,
\begin{equation}\label{eq:map-alpha-positive}
H_g([f^*\eta])>0.
\end{equation}

Let $Z$ be a positive-dimensional irreducible fibre component of $f$, with $k=\dim_{\mathbb C}Z\ge1$. Since $f$ is constant on $Z$, $f^*\eta|_Z=0$, so $\int_Z(f^*\eta)^k=0$. Set $\alpha=H_g([f^*\eta])$ and write $\alpha-f^*\eta=dd^c u$. Since both forms are closed,
\[
 \alpha^k-(f^*\eta)^k
 =dd^c\!\left(u\sum_{j=0}^{k-1}\alpha^j\wedge(f^*\eta)^{k-1-j}\right).
\]
Pairing with the closed integration current $[Z]$ yields, even when $Z$ is singular,
\begin{equation}\label{eq:map-stokes}
\int_ZH_g([f^*\eta])^k=\int_Z(f^*\eta)^k.
\end{equation}
Hence $\int_ZH_g([f^*\eta])^k=0$. But $Z$ is a positive-dimensional complex subvariety and $H_g([f^*\eta])>0$, so $\int_ZH_g([f^*\eta])^k>0$, a contradiction. Therefore no Hermitian metric satisfies \eqref{eq:top}, and $M$ admits no geometrically Bott--Chern formal metric.
\end{proof}

\begin{corollary}\label{cor:blowup}
Let $N$ be a nonempty compact complex submanifold of a compact K\"ahler manifold $M$ with complex codimension at least two. Then $\operatorname{Bl}_NM$ admits no metric satisfying \eqref{eq:top}. In particular, it admits no BC-formal or ABC-formal metric.
\end{corollary}
\begin{proof}
The blow-up map has degree one. Over each point of $N$, its fibre is a projective space of positive dimension. Apply Theorem~\ref{thm:map} and Lemma~\ref{lem:abc}.
\end{proof}

\begin{lemma}\label{lem:regular}
Let $f:M\to N$ be a surjective holomorphic map, where $M$ is compact complex and $(N,\eta)$ is compact K\"ahler of dimension $m$. For every $u\in C^\infty(M,\mathbb R)$, there exists $x\in M$ such that
\[
\operatorname{rank}_{\mathbb C}df_x=m
\quad\text{and}\quad
(f^*\eta+dd^c u)_x\ge \frac12(f^*\eta)_x .
\]
\end{lemma}
\begin{proof}
Let $D$ be the image of the critical locus of $f$. The critical locus is analytic. By Remmert's proper mapping theorem, $D$ is analytic. By Sard's theorem, $D\ne N$. By \cite[Lemma~2.1(i)]{DP}, after rescaling, there is a quasi-plurisubharmonic function $\rho$ on $N$ with logarithmic poles along $D$, smooth on $N\setminus D$, and
\begin{equation}\label{eq:rho-dd}
dd^c\rho\ge -\eta/2.
\end{equation}
If $D=\varnothing$, set $\rho=0$. If $D=\varnothing$, then $u-\rho\circ f=u$ attains a minimum on compact $M$. If $D\ne\varnothing$, then $u-\rho\circ f\to+\infty$ near $f^{-1}(D)$. Hence $u-\rho\circ f$ attains a minimum at some $x\notin f^{-1}(D)$. At $x$, $dd^c(u-\rho\circ f)\ge 0$. Thus $dd^c u\ge f^*dd^c\rho$. By \eqref{eq:rho-dd}, $dd^c u\ge -f^*\eta/2$. Therefore $(f^*\eta+dd^c u)_x\ge \frac12(f^*\eta)_x$. Since $x\notin f^{-1}(D)$, $x$ is not a critical point. Hence $\operatorname{rank}_{\mathbb C}df_x=m$.
\end{proof}

The next result concerns the \emph{reduced} fibres. A holomorphic map can still ramify along a smooth reduced fibre.

\begin{theorem}\label{thm:fibre}
Let $M\in\mathcal C$ have complex dimension $n$ and admit a Hermitian metric $g$ satisfying \eqref{eq:top}. If $f:M\to N$ is a surjective holomorphic map onto a compact K\"ahler manifold of dimension $m$, every fibre with its reduced structure is a smooth, possibly disconnected complex submanifold of dimension $n-m$. For any K\"ahler form $\eta$ on $N$, the kernel of $H_g([f^*\eta])$ defines a nonsingular holomorphic foliation whose leaves are the connected components of the reduced fibres.
\end{theorem}
\begin{proof}
Let $\eta$ be a K\"ahler form on $N$. By Theorem~\ref{thm:big}, $M$ has a K\"ahler form $\kappa$. Since $f^*\eta$ is smooth, closed and semipositive, its class is nef. By Proposition~\ref{prop:cone},
\begin{equation}\label{eq:fibre-Hg-semipos}
H_g([f^*\eta])\ge0
\end{equation}
and has constant rank. At regular points of $f$, $\operatorname{rank} f^*\eta=m$, and everywhere $\operatorname{rank} f^*\eta\le m$. Since $H_g([f^*\eta])$ and $f^*\eta$ are cohomologous,
\begin{equation}\label{eq:fibre-integrals}
\int_M H_g([f^*\eta])^m\wedge\kappa^{n-m}>0,
\qquad
\int_M H_g([f^*\eta])^{m+1}\wedge\kappa^{n-m-1}=0\quad(m<n).
\end{equation}
By \eqref{eq:fibre-Hg-semipos} and \eqref{eq:fibre-integrals}, $\operatorname{rank} H_g([f^*\eta])=m$. Thus $\ker H_g([f^*\eta])$ has complex rank $n-m$.

Let $F$ be an irreducible fibre component with $\dim F=k$. For $k=0$ the bound $k\le n-m$ and the kernel inclusion below are immediate. For $k\ge1$, since $f|_F$ is constant, $f^*\eta|_F=0$. By Stokes,
\begin{equation}\label{eq:fibre-stokes}
\int_F H_g([f^*\eta])\wedge\kappa^{k-1}
=
\int_F f^*\eta\wedge\kappa^{k-1}=0.
\end{equation}
On $F_{\mathrm{reg}}$, the trace of $H_g([f^*\eta])|_{F_{\mathrm{reg}}}$ with respect to $\kappa|_{F_{\mathrm{reg}}}$ is nonnegative and has zero integral, so $H_g([f^*\eta])|_{F_{\mathrm{reg}}}=0$. Since a vector of zero squared length for a semipositive form lies in its kernel, $TF_{\mathrm{reg}}\subset\ker H_g([f^*\eta])$. Hence $k\le n-m$.

The fibre is defined by $m$ holomorphic equations, so each component has dimension at least $n-m$. Thus every fibre has pure dimension $n-m$. Let $D=\ker H_g([f^*\eta])$. At every regular point of $f$, the fibre is locally smooth with tangent space $\ker df$, so $D=\ker df$ there. The section $D^{1,0}$ of the Grassmann bundle of $T^{1,0}M$ is holomorphic on the dense regular locus of $f$; its $\bar\partial$ vanishes everywhere by continuity in local holomorphic charts, so $D^{1,0}$ is a holomorphic subbundle. By Corollary~\ref{cor:foliation}, $D$ is involutive, and the holomorphic Frobenius theorem gives a nonsingular holomorphic foliation.

By density, $df(D)=0$ everywhere. In holomorphic coordinates $(z,w)\in\mathbb C^m\times\mathbb C^{n-m}$ adapted to $D$, $f(z,w)=F(z)$. The germ of the fibre at $(z_0,w_0)$ is the product of the germ of $F^{-1}(F(z_0))$ at $z_0$ with a polydisc of dimension $n-m$. By purity of dimension, the first germ must be zero-dimensional. Its reduction consists of a single point. Consequently, the reduced fibre is locally the plaque $z=z_0$, and its connected components are exactly the leaves.
\end{proof}
For instance, when $d>1$, the map $[z_0:z_1]\mapsto[z_0^d:z_1^d]$ on $\mathbb P^1$ is ramified at $0$ and $\infty$. The Fubini--Study metric satisfies \eqref{eq:top}, and each of these two fibres reduces to a single point.

Take a compact K\"ahler manifold $M$. Let $V=H^0(M,\Omega_M^1)$ be the space of global holomorphic one-forms. The Albanese torus is $\operatorname{Alb}(M)=V^*/\Lambda$, the quotient of the complex linear dual \(V^*\) by the period lattice \(\Lambda\) of functionals $\theta\mapsto\int_\gamma\theta$ over integral one-cycles $\gamma$. Fix a base point $x_0$. The Albanese map sends $x$ to $\theta\mapsto\int_{x_0}^{x}\theta$, modulo periods.

\begin{corollary}\label{cor:alb}
Let $M\in\mathcal C$ admit a BC-formal Hermitian metric. Then every nonzero holomorphic $p$-form is nowhere zero, $h^{p,q}(M)\leq\binom np\binom nq$, and the Albanese map is a surjective holomorphic submersion. If $h^{1,0}(M)=n$, then $M$ is a complex torus.
\end{corollary}
\begin{proof}
By Theorem~\ref{thm:big}, $M$ is K\"ahler. By Lemma~\ref{lem:eval}, evaluation is injective on each $\mathcal H_{BC}^{p,q}$, so by the K\"ahler $\partial\bar\partial$-lemma,
\[
h^{p,q}(M)=\dim_{\mathbb C}H_{BC}^{p,q}(M,g)\le\binom np\binom nq.
\]
Let $\omega$ be a holomorphic $p$-form on $M$. Since $\omega$ is holomorphic, $\bar\partial\omega=0$; with respect to an auxiliary K\"ahler metric, $\bar\partial^*\omega=0$ by bidegree, and the K\"ahler identities give $d\omega=0$. Since $(\partial\bar\partial)^*_g\omega=0$ by bidegree, $\omega$ is Bott--Chern harmonic for $g$. By injectivity of evaluation,
\begin{equation}\label{eq:alb-nowhere}
\omega\ne0
\quad\Longrightarrow\quad
\omega_x\ne0
\quad\text{for every }x\in M.
\end{equation}
Thus every nonzero holomorphic $p$-form is nowhere zero.

Let $\alpha:M\to\operatorname{Alb}(M)$ be the Albanese map. Its differential $d\alpha_x$ evaluates a basis of the $q=h^{1,0}(M)$ global holomorphic one-forms. A linear dependence among their evaluations would give a nonzero global one-form vanishing at $x$, contrary to \eqref{eq:alb-nowhere}; hence $\operatorname{rank}d\alpha_x=q$ at every $x$, and $\alpha$ is a submersion. The map $\alpha$ is proper, and its image is open and closed in $\operatorname{Alb}(M)$, so $\alpha$ is surjective. If $q=n$, then $\alpha$ is a finite unramified cover of a complex torus, so $M$ is a complex torus.
\end{proof}

For manifolds in $\mathcal C$, Corollary~\ref{cor:alb} yields the Albanese submersion without requiring the extra constant-length condition on Bott--Chern harmonic $(1,0)$-forms imposed in \cite[Theorem~6]{ST}. One may also compare the dimension bounds for ABC-formality and BC(CN)-formality in \cite[Theorem~2 and Corollary~2]{ST}.

The canonical bundle $K_M$ is the top exterior power of the holomorphic cotangent bundle. A nowhere-zero section of $H^0(M,K_M)$ gives a holomorphic trivialization $K_M\cong M\times\mathbb C$. In local holomorphic coordinates, let $(g_{i\bar j})$ be the Hermitian metric matrix. The first-Chern Ricci form of $g$ is $\rho_g^C=-\ii\partial\bar\partial\log\det(g_{i\bar j})$. For a K\"ahler metric this is the Ricci form; Ricci-flat means this form vanishes.

\begin{corollary}\label{cor:ric}
Suppose a compact complex manifold $M$ admits a BC-formal metric $g$ and $H^0(M,K_M)\neq0$. Then $K_M$ is holomorphically trivial and the first Chern--Ricci form of $g$ vanishes. If $M\in\mathcal C$, then for every K\"ahler class $a$, $H_g(a)$ is its Ricci--flat K\"ahler representative. In particular, any BC-formal metric on a complex torus is first Chern--Ricci --flat.
\end{corollary}
\begin{proof}
Let $\Psi\in H^0(M,K_M)$ with $\Psi\neq0$. Then $\Psi$ is a holomorphic $(n,0)$-form, so $\bar\partial\Psi=0$ and $\partial\Psi=0$; hence $d\Psi=0$ and $\Psi$ is Bott--Chern harmonic. By BC-formality, $\Psi\wedge\bar\Psi$ is Bott--Chern harmonic. By Lemma~\ref{lem:top},
\begin{equation}\label{eq:ric-psi-wedge}
\ii^{n^2}\Psi\wedge\bar\Psi=c\,dv_g,\qquad c\in\mathbb R.
\end{equation}
The form $\ii^{n^2}\Psi\wedge\bar\Psi$ is nonnegative and nonzero at some point, so $c>0$. By \eqref{eq:ric-psi-wedge}, $\Psi$ has no zero, and $\Psi$ trivializes $K_M$.

Write locally $\Psi=f\,dz_1\wedge\cdots\wedge dz_n$ with $f$ holomorphic. Since $\Psi$ has no zero, $f\neq0$. Then
\begin{equation}\label{eq:ric-local-psi}
\ii^{n^2}\Psi\wedge\bar\Psi=|f|^2(\ii)^n\bigwedge_{j=1}^n(dz_j\wedge d\bar z_j).
\end{equation}
By \eqref{eq:ric-psi-wedge} and \eqref{eq:ric-local-psi}, $\log\det(g_{i\bar j})=\log|f|^2+\mathrm{const}$. Since $f$ is holomorphic and nonzero, $\partial\bar\partial\log|f|^2=0$. Therefore
\[
\rho_g^C=-\ii\partial\bar\partial\log\det(g_{i\bar j})=0.
\]

Now let $M\in\mathcal C$ and let $a$ be a K\"ahler class. By Theorem~\ref{thm:big}, $H_g(a)$ is a K\"ahler form. By \eqref{eq:top} and Lemma~\ref{lem:top}, $H_g(a)^n=c'\,dv_g$ for a positive constant $c'$. The proportional volume forms have the same Chern--Ricci form, so $\rho^C_{H_g(a)}=\rho^C_g=0$. By the uniqueness part of the Calabi--Yau theorem \cite{Yau}, a fixed K\"ahler class has at most one K\"ahler representative with prescribed Ricci form. Hence the Ricci-flat K\"ahler representative in $a$ is unique.
\end{proof}

The projective space $\mathbb{P}^m$ parametrizes lines in $\mathbb{C}^{m+1}$, and its dual $(\mathbb{P}^m)^*$ parametrizes hyperplanes. A complete flag in $\mathbb{C}^{m+1}$ is a nested chain of subspaces of dimensions $1,2,\ldots,m$.

\begin{theorem}\label{thm:flags}
Let $M\in\mathcal C$ be a compact complex manifold admitting a BC-formal metric. Then there is no surjective holomorphic map from $M$ onto the incidence variety
\[
I_m=\{(L,H)\in\mathbb P^m\times(\mathbb P^m)^*:L\subset H\},\qquad m\geq2.
\]
\end{theorem}
\begin{proof}
Assume that $f:M\to I_m$ is surjective. By Theorem~\ref{thm:big}, $M$ is then K\"ahler. Let $a,b$ denote the pullbacks to $I_m$ of the hyperplane classes from the two factors. Apply the rank computation in the proof of Theorem~\ref{thm:fibre} to the compositions of $f$ with the projections. The forms $H_g(f^*a)$ and $H_g(f^*b)$ are semipositive of rank $m$. The same computation, applied to $f$ and the K\"ahler class $a+b$, shows that their sum has rank $2m-1$.

The incidence variety has complex dimension $2m-1$. Its divisor class in the ambient product is the sum of the two ambient hyperplane classes, which restrict to $a$ and $b$. Over a line $L$, the first projection has fibre the hyperplanes containing $L$, parametrized by the lines in $(\mathbb C^{m+1}/L)^*$. Since $b$ restricts to the hyperplane class on each projective-space fibre, the projective bundle theorem gives that $\{a^j b^{m-1-j}\}_{0\le j\le m-1}$ is a basis of $H^{2m-2}(I_m;\mathbb R)$. Integration on the ambient product gives
\begin{equation}\label{eq:flag-intersections}
\int_{I_m}a^m b^{m-1}
=
\int_{I_m}a^{m-1}b^m
=
1,
\qquad
a^{m+1}=b^{m+1}=0.
\end{equation}
Let $Q(a,b)=\sum_{k=0}^{m}(-1)^k a^{m-k}b^k$. For $0\le j\le m-1$, by \eqref{eq:flag-intersections},
\[
\int_{I_m}Q(a,b)a^j b^{m-1-j}
=(-1)^j\int a^m b^{m-1}+(-1)^{j+1}\int a^{m-1}b^m=0.
\]
Thus $Q(a,b)$ pairs to zero with every basis element. By Poincar\'e duality,
\begin{equation}\label{eq:flag-Q-zero}
Q(a,b)=0.
\end{equation}
Pullback and the $\partial\bar\partial$-lemma give the same relation in Bott--Chern cohomology. By BC-formality, $Q(H_g(f^*a),H_g(f^*b))$ is harmonic. By \eqref{eq:flag-Q-zero} and uniqueness of the harmonic representative,
\begin{equation}\label{eq:flag-Q-harmonic-zero}
Q(H_g(f^*a),H_g(f^*b))=0
\end{equation}
as a differential form.

At any point, quotient the complex tangent space by $\ker(H_g(f^*a)+H_g(f^*b))=\ker H_g(f^*a)\cap\ker H_g(f^*b)$. On the quotient of dimension $2m-1$, the induced forms $A$ and $B$ are semipositive of rank $m$, and their sum is positive. The kernels $K_A=\ker A$ and $K_B=\ker B$ have dimension $m-1$ and intersect trivially. Since $m\ge2$, choose a complex line $L\subset K_B$. Put $W=K_A\oplus L$. On $W$, $\operatorname{rank}A=1, \operatorname{rank}B=m-1$. Hence only the term with $k=m-1$ can survive in $Q(A,B)$. The restrictions of $A$ and $B$ to $W$ are positive on $L$ and $K_A$ respectively and vanish on the complementary summands. Therefore
\[
Q(A,B)|_W=(-1)^{m-1}(A\wedge B^{m-1})|_W\ne0,
\]
contradicting \eqref{eq:flag-Q-harmonic-zero}.
\end{proof}
Kotschick and Terzi\'c \cite[Theorem~1]{KT} rule out geometrically formal Riemannian metrics on closed oriented manifolds whose cohomology ring is that of $I_m$ (denoted $F_{m-1}$ in their paper). In the present setting, the relation between the two pullback classes yields an obstruction even when $\dim M>\dim I_m$. In particular, the full flag manifold of $\mathbb C^{m+1}$ carries no BC-formal metric for $m\ge2$, since the holomorphic map that remembers only the line and the hyperplane surjects onto $I_m$.

\begin{remark}
The top-power condition alone does not suffice for Theorem~\ref{thm:flags}. On $I_m$, restrict the product Fubini--Study metric from the ambient product. The connected group $\mathrm{SU}(m+1)$ acts transitively by holomorphic isometries and trivially on de Rham cohomology, hence also on Bott--Chern cohomology by the $\partial\bar\partial$-lemma. By uniqueness of harmonic representatives, every Bott--Chern harmonic $(1,1)$-form is invariant. Its top power is therefore a constant multiple of the volume form, so \eqref{eq:top} holds. The identity map of $I_m$ precludes BC-formality.
\end{remark}

\section{Geometrically formal K\"ahler metrics and rigidity}\label{sec:alg}
For a manifold in Fujiki's class $\mathcal C$, Theorem~\ref{thm:big} produces a K\"ahler metric from a BC-formal metric. We now determine its harmonic forms in every degree. A class $c$ of degree $m\le n$ is called \emph{primitive} with respect to a K\"ahler class $b$ if $b^{n-m+1}c=0$. The crucial observation is that BC-formality converts this cohomological relation into a pointwise identity.

\begin{theorem}\label{thm:formal-kahler}
Let $M\in\mathcal C$ admit a BC-formal Hermitian metric $g$. Then $M$ is K\"ahler. For every K\"ahler class $b$, the form $\kappa=H_g(b)$ defines a geometrically formal K\"ahler metric $g_\kappa$ by $g_\kappa(U,V)=\kappa(U,JV)$. For every $k$,
\[
\mathcal H_{\mathrm{dR}}^k(M,g_\kappa;\mathbb C)
=
\bigoplus_{p+q=k} H_{BC}^{p,q}(M,g).
\]
A compact complex manifold in $\mathcal C$ therefore admits a BC-formal Hermitian metric if and only if it admits a geometrically formal K\"ahler metric.
\end{theorem}

\begin{proof}[Proof of Theorem~\ref{thm:formal-kahler}]
By Theorem~\ref{thm:big}, $M$ is K\"ahler, and $\kappa$ is a K\"ahler form. The $\partial\bar\partial$-lemma gives Here $H_{BC}^{p,q}(M)\cong H^{p,q}(M)$, where $H^{p,q}(M)$ denotes the $(p,q)$-summand in the Hodge decomposition of $H_{\mathrm{dR}}^{p+q}(M;\mathbb C)$. Let $u\in H_{BC}^{p,q}(M,g)$ and $k=p+q$. The cohomological Lefschetz decomposition with respect to $b$ \cite[Ch.~3]{HuyBook} gives
\[
[u]=\sum_r b^r c_r,\qquad
c_r\in H^{p-r,q-r}(M),\qquad
b^{n-k_r+1}c_r=0,\qquad
k_r=k-2r\le n.
\]
Here $\max(0,k-n)\le r\le\min(p,q)$, so $0\le r\le n-k_r$. Let $u_r$ be the $g$-Bott--Chern harmonic representative of $c_r$. If the type of $\kappa^{n-k_r+1}\wedge u_r$ is outside the range of forms, the product is zero by bidegree. Otherwise it is Bott--Chern harmonic by BC-formality, and its de Rham class vanishes because $c_r$ is primitive; the $\partial\bar\partial$-lemma gives zero Bott--Chern class, so the product vanishes by uniqueness of the harmonic representative. Thus $u_r$ is pointwise primitive for $\kappa$. Therefore $\sum_r\kappa^r\wedge u_r$ is Bott--Chern harmonic and represents $[u]$, and uniqueness gives $u=\sum_r\kappa^r\wedge u_r$. The pointwise Weil identity \cite[Ch.~1]{HuyBook} gives
\begin{equation}
*_{g_\kappa}(\kappa^r\wedge u_r)
=
C_{r}\,\kappa^{n-k_r-r}\wedge u_r,
\label{eq:formal-kahler-weil}
\end{equation}
where, for the complex-linear star and a form $u_r$ of type $(p-r,q-r)$,
\[
 C_r=(-1)^{k_r(k_r+1)/2}\,\ii^{\,p-q}\,\frac{r!}{(n-k_r-r)!}.
\]
In particular, these coefficients are constant on $M$.

Every term on the right-hand side of \eqref{eq:formal-kahler-weil} is closed, hence $d(*_{g_\kappa}u)=0$. Since $du=0$, we obtain an inclusion of spaces of differential forms
\[
 \bigoplus_{p+q=k}H_{BC}^{p,q}(M,g)
 \ \subseteq\ \mathcal H_{\mathrm{dR}}^k(M,g_\kappa;\mathbb C).
\]
By the $\partial\bar\partial$-lemma,
\[
\dim\bigoplus_{p+q=k} H_{BC}^{p,q}(M,g)=b_k(M)=\dim \mathcal H_{\mathrm{dR}}^k(M;\mathbb C).
\]
Hence
\begin{equation}
\mathcal H_{\mathrm{dR}}^k(M,g_\kappa;\mathbb C)
=
\bigoplus_{p+q=k} H_{BC}^{p,q}(M,g).
\label{eq:formal-kahler-dR-BC-decomp}
\end{equation}
Taking the sum over all $k$ of the right-hand side of \eqref{eq:formal-kahler-dR-BC-decomp}, we obtain a space that is closed under the wedge product by BC-formality. Consequently, $g_\kappa$ is geometrically formal.

Conversely, when the K\"ahler metric is geometrically formal, the K\"ahler identities allow one to identify the Bott--Chern harmonic spaces with the pure-type summands of the de Rham harmonic space. Consequently, BC-formality follows from closure under exterior multiplication.
\end{proof}

By \cite[Theorem~1.3]{GN}, every holomorphic $p$-form is parallel for every $g_\kappa$. For $p=1$, this gives another proof of the submersion claim in Corollary~\ref{cor:alb}. We return to the original metric $g$ and its fundamental form $\omega$.

\begin{proposition}\label{prop:inverse}
Let $g$ be BC-formal on a compact complex $n$-fold $M$. Assume $H_{BC}^{1,1}(M,g)$ contains a positive real form. Then $g$ is K\"ahler if and only if $d\bigl(*_g\gamma^{n-1}\bigr)=0$ for every positive real $\gamma\in H_{BC}^{1,1}(M,g)$.
\end{proposition}
\begin{proof}
If $g$ is K\"ahler, BC-formality and the K\"ahler identities give that $\gamma^{n-1}$ is de Rham harmonic. Hence $d(*_g\gamma^{n-1})=0$. Conversely, fix a positive real $\gamma\in H_{BC}^{1,1}(M,g)$. By BC-formality and Lemma~\ref{lem:top}, $P_\gamma=\gamma^n/\omega^n$ is a positive constant. Define
\begin{equation}\label{eq:def-I}
\mathcal I_g(\gamma)=\frac{*_g\gamma^{n-1}}{(n-1)!\,P_\gamma}.
\end{equation}
By Hodge star duality, $\mathcal I_g(\gamma)$ is Aeppli harmonic. By hypothesis, $d\mathcal I_g(\gamma)=0$. By \eqref{eq:bc} and \eqref{eq:a}, $\mathcal I_g(\gamma)$ is Bott--Chern harmonic.

Choose a $g$-unitary frame diagonalizing $\gamma$, with eigenvalues $\lambda_1,\ldots,\lambda_n>0$. The $i$th diagonal entry of $\mathcal I_g(\gamma)$ is $\prod_{j\ne i}\lambda_j/P_\gamma=\lambda_i^{-1}$. Hence $\mathcal I_g(\gamma)>0$. Start with a positive Bott--Chern harmonic $\gamma_0$. Set $\gamma_{j+1}=\frac12\bigl(\gamma_j+\mathcal I_g(\gamma_j)\bigr)$. Every $\gamma_j$ is positive and Bott--Chern harmonic. At each point, choose a single $g$-unitary frame diagonalizing all $\gamma_j$. Each eigenvalue $x_j$ satisfies $x_{j+1}=\frac12(x_j+x_j^{-1})$. Thus $x_j\ge1$ for $j\ge1$. For $x\ge1$,
\begin{equation}\label{eq:contraction}
0\le \frac12(x+x^{-1})-1
=\frac{(x-1)^2}{2x}
\le \frac12(x-1).
\end{equation}
By \eqref{eq:contraction},
\begin{equation}\label{eq:gamma-estimate}
0\le \gamma_j-\omega\le 2^{1-j}(\gamma_1-\omega)
\qquad (j\ge1).
\end{equation}
By compactness, \eqref{eq:gamma-estimate} gives uniform convergence $\gamma_j\to\omega$. The space $H_{BC}^{1,1}(M,g)$ is finite-dimensional and closed in $L^2(g)$. Hence $\omega\in H_{BC}^{1,1}(M,g)$. In particular, $d\omega=0$.
\end{proof}

\begin{proof}[Proof of Theorem~\ref{thm:main}]
Assume that $g$ is ABC-geometrically formal. By \cite[Remark~4.8]{MS}, $g$ is geometrically Bott--Chern formal and \eqref{eq:top} holds. By Theorem~\ref{thm:big}, $M$ is K\"ahler. Let $\alpha$ be the Bott--Chern harmonic representative of a K\"ahler class. Then $\alpha$ is positive.

Since $M$ satisfies the $\partial\bar\partial$-lemma, \cite[Lemma~1]{ST} gives
\[
H_{BC}^{p,q}(M,g)=H_{A}^{p,q}(M,g)
\qquad\text{for all }p,q.
\]
It follows that $\alpha$ is simultaneously $d$-closed and $d_g^*$-closed. Moreover, on a manifold satisfying the $\partial\bar\partial$-lemma, ABC-formality implies Riemannian geometric formality of $g$ as well \cite[Remark~4.8]{MS}.

Define $A$ by
\[
g(AU,V)=\alpha(U,JV).
\]
Then $A$ is positive, self-adjoint, and commutes with $J$. The skew-adjoint endomorphism associated with $\alpha$ is $JA$. Thus
\[
(JA)^2=-A^2.
\]

According to \cite[Proposition~4.2(i)]{GN}, $(JA)^2$ has constant eigenvalues and its eigensubbundles have constant rank. Since $A$ is positive, for $\lambda>0$ the $(-\lambda^2)$-eigensubbundle of $(JA)^2$ is precisely $E_\lambda=\ker(A-\lambda\,\mathrm{id})$. By part~(ii) of the same proposition, the two-form on $E_\lambda$ associated with $JA/\lambda$, extended by zero on $E_\lambda^\perp$, is $g$-harmonic. On $E_\lambda$, we have
\[
JA/\lambda=J.
\]
Hence this form is the summand of $\omega$ on $E_\lambda$. Summing over $\lambda$ shows that $\omega$ is closed. Therefore $g$ is K\"ahler.

Conversely, assume that $g$ is a geometrically formal K\"ahler metric. By the K\"ahler identities,
\[
H_{BC}^{p,q}(M,g)=H_{A}^{p,q}(M,g)=H_{d}^{p,q}(M,g),
\]
where $H_{d}^{p,q}(M,g)$ is the pure-type component of the de Rham harmonic space. Hence $\mathcal H_{BC}^{\bullet,\bullet}+\mathcal H_{A}^{\bullet,\bullet}$ is closed under $\partial$, $\bar\partial$, and exterior multiplication. Therefore $g$ is ABC-geometrically formal.
\end{proof}

A compact complex torus is the quotient $\mathbb C^n/\Lambda$, where $\Lambda$ is the integer span of a real basis of $\mathbb C^n$. A K\"ahler metric is flat if its Riemann curvature tensor vanishes.

\begin{theorem}\label{thm:torus}
A Hermitian metric on a compact complex torus is BC-formal if and only if it is flat K\"ahler. Consequently, a BC-formal metric on $M\in\mathcal C$ with $h^{1,0}(M)=\dim_{\mathbb C}M$ is flat K\"ahler.
\end{theorem}
\begin{proof}
Let $g$ be a BC-formal metric on $M=\mathbb C^n/\Lambda$. The coordinate one-forms $dz^1,\dots,dz^n$ and their conjugates descend to $M$; they are closed and Bott--Chern harmonic by bidegree. Hence BC-formality makes the positive translation-invariant volume form $V=\bigwedge_{j=1}^n(\ii\,dz^j\wedge d\bar z^j/2)$ Bott--Chern harmonic. By Lemma~\ref{lem:top},
\begin{equation}\label{eq:V-Cdv}
V=C\,dv_g
\end{equation}
for a positive constant $C$. A form is translation invariant if $T_a^*$ fixes it for every translation $T_a$, $a\in M$.

For each invariant holomorphic vector field $Z_j=\partial/\partial z^j$, let $\iota_{Z_j}V$ be the insertion of $Z_j$ in the first slot of $V$. It equals a constant multiple of the exterior product of the invariant coordinate one-forms and their conjugates; by BC-formality, it is therefore Bott--Chern harmonic of type $(n-1,n)$. The complex-linear Hodge-star identity for contraction of a volume form gives
\begin{equation}\label{eq:star-iota}
*\iota_{Z_j}V=(-1)^{2n-1}C\,g(Z_j,\cdot),
\end{equation}
where $g$ also denotes its complex-bilinear extension. Then $g(Z_j,\cdot)$ is a $(0,1)$-form, and $*\iota_{Z_j}V$ is a constant multiple of it. Since $*\iota_{Z_j}V$ is Aeppli harmonic by Hodge star duality, so is $g(Z_j,\cdot)$; hence $\partial\bar\partial g(Z_j,\cdot)=0$. Since the complex torus $M$ satisfies the $\partial\bar\partial$-lemma, $\bar\partial g(Z_j,\cdot)$ is $\bar\partial$-exact and $\partial$-closed of type $(0,2)$, hence $\partial\bar\partial$-exact. There are no forms of type $(-1,1)$, so
\begin{equation}\label{eq:dbar-theta}
\bar\partial g(Z_j,\cdot)=0.
\end{equation}
The coordinate expression $\omega=\ii\sum_j dz^j\wedge g(Z_j,\cdot)$ and \eqref{eq:dbar-theta} give $\bar\partial\omega=0$. Since $\omega$ is real, $\bar\partial\omega=0$ implies $\partial\omega=0$. Therefore $d\omega=0$, and $g$ is K\"ahler.

Equation~\eqref{eq:V-Cdv} yields $\rho^C_g=0$. Since $g$ is now K\"ahler, it follows that $g$ is Ricci-flat. For every translation $T_a$, the form $T_a^*\omega$ is likewise Ricci-flat and lies in $[\omega]$, because $T_a$ is isotopic to the identity. By uniqueness in the Calabi--Yau theorem \cite{Yau}, we obtain $T_a^*\omega=\omega$. Hence $\omega$ has constant coefficients on the universal cover, and $g$ is flat.

Conversely, flat K\"ahler metrics are geometrically formal \cite[Corollary~3]{ST}, and hence BC-formal by the K\"ahler identities. The final assertion follows from Corollary~\ref{cor:alb}. This eliminates the constant-length hypothesis in the maximal-dimensional case of \cite[Theorem~6]{ST} on class $\mathcal C$.
\end{proof}

\begin{lemma}\label{lem:oneforms}
Let a compact connected Lie group $G$ act transitively by holomorphic transformations on a compact K\"ahler manifold $M$. Every $G$-invariant real one-form on $M$ is closed.
\end{lemma}
\begin{proof}
Average a K\"ahler form over $G$. This gives a $G$-invariant K\"ahler form $\sigma$. Write $\mathfrak g=\operatorname{Lie}(G)$ and $\mathfrak s=[\mathfrak g,\mathfrak g]$. For $X\in\mathfrak g$, let $X_M$ be its fundamental vector field. Since $d\sigma=0$ and $\mathcal L_{X_M}\sigma=0$, Cartan's formula gives $\iota_{[U_M,V_M]}\sigma=d(\iota_{U_M}\iota_{V_M}\sigma)$.
Hence
\begin{equation}\label{eq:exact-s}
\iota_{X_M}\sigma \text{ is exact for every } X\in\mathfrak s.
\end{equation}
This holds for either sign convention for fundamental vector fields.

Let $T$ be a maximal torus of the compact connected semisimple group $[G,G]$. Choose $X\in\operatorname{Lie}(T)$ such that the $1$-parameter subgroup generated by $X$ is dense in $T$. By \eqref{eq:exact-s}, choose a potential $f$ with $df=\iota_{X_M}\sigma$. Let $x$ be a maximum of $f$. Then $df_x=0$, so $\iota_{X_M(x)}\sigma_x=0$. Since $\sigma_x$ is nondegenerate, $X_M(x)=0$. Therefore $T$ fixes $x$. If $\mathfrak s=0$, take $T$ trivial; the same conclusion holds.

Let $\theta$ be a $G$-invariant $1$-form. Let $\pi_x:G\to M$ be the orbit map. Then $\pi_x^*\theta$ is left invariant and right $T$-invariant. Hence the covector $(\pi_x^*\theta)_e$ is $\operatorname{Ad}(T)$-invariant and vanishes on $\operatorname{Lie}(T)$. In the root decomposition of $\mathfrak s_{\mathbb C}$, the zero weight space is $\operatorname{Lie}(T)_{\mathbb C}$. An $\operatorname{Ad}(T)$-invariant covector vanishes on every nonzero weight space. Therefore
\begin{equation}\label{eq:annihilate}
(\pi_x^*\theta)_e([\mathfrak g,\mathfrak g])=0.
\end{equation}
For a left-invariant one-form, $d(\pi_x^*\theta)(U,V)=-(\pi_x^*\theta)_e([U,V])$. By \eqref{eq:annihilate}, $d(\pi_x^*\theta)=0$. Since $\pi_x$ is a surjective submersion, $d\theta=0$.
\end{proof}

\begin{theorem}\label{thm:homogeneous}
Let $M=G/K$ be a compact homogeneous K\"ahler manifold. Here $G$ is a compact connected Lie group acting transitively by holomorphic transformations, and $K$ is the isotropy subgroup. A $G$-invariant Hermitian metric is BC-formal if and only if it is K\"ahler and geometrically formal in the Riemannian sense. This applies to compact generalized flag manifolds and their products with complex tori.
\end{theorem}
\begin{proof}
Let $g$ be $G$-invariant. If $g$ is BC-formal and $n=1$, every Hermitian metric is K\"ahler by degree. The K\"ahler identities give the assertion. Assume $n\ge2$. Every Bott--Chern harmonic form for $g$ is $G$-invariant. Indeed, $G$ is connected. Hence $G$ acts trivially on $H_{\mathrm{dR}}^\bullet(M)$. By the $\partial\bar\partial$-lemma, $G$ acts trivially on Bott--Chern cohomology. Pullback by a holomorphic isometry preserves harmonicity. Uniqueness of harmonic representatives gives invariance.

Let $\eta$ be an invariant Hermitian form. We claim that $d\eta^{n-1}=0$. Let $*_\eta$ be the Hodge star of $\eta$, and let $\delta_\eta$ be the codifferential. Since
\[
*_\eta\eta=\eta^{n-1}/(n-1)!,
\]
balancedness is equivalent to $\delta_\eta\eta=0$. The one-form $\delta_\eta\eta$ is invariant. By Lemma~\ref{lem:oneforms}, $d\delta_\eta\eta=0$. Integration by parts gives
\[
\|\delta_\eta\eta\|_{L^2(\eta)}^2
=(\eta,d\delta_\eta\eta)_{L^2(\eta)}=0.
\]
Hence $\delta_\eta\eta=0$. Thus $\eta$ is balanced.

For generalized flag manifolds, balancedness of invariant Hermitian metrics also follows from \cite[Lemma~5.2]{fino2019astheno}. Let $\eta$ be an invariant Hermitian form with $\partial\bar\partial\eta=0$. Then $\eta$ is balanced and pluriclosed. Hence $\eta$ is K\"ahler \cite[Remark~1]{AI}. We give the pointwise argument. If $n=2$, balancedness is $d\eta=0$. If $n\ge3$, balancedness gives $\partial\eta\wedge\eta^{n-2}=0$. Hence $\partial\eta$ is primitive. The product rule gives
\begin{equation}\label{eq:primitive-product}
0=\partial\bar\partial\eta^{n-1}
=(n-1)(n-2)\partial\eta\wedge\bar\partial\eta\wedge\eta^{n-3}.
\end{equation}
For a primitive $(2,1)$-form $\xi$, the pointwise Hodge--Riemann identity gives
\begin{equation}\label{eq:hr}
\xi\wedge\bar\xi\wedge\eta^{n-3}
=C_n|\xi|_\eta^2\eta^n,
\end{equation}
where $C_n$ is a nonzero purely imaginary constant depending only on $n$. Set $\xi=\partial\eta$. By \eqref{eq:primitive-product} and \eqref{eq:hr}, $|\partial\eta|_\eta^2=0$. Hence $\partial\eta=0$. Thus $d\eta=0$.

By Theorem~\ref{thm:big}, there exists a positive Bott--Chern harmonic $(1,1)$-form. For every such $\gamma$, $\eta=\mathcal I_g(\gamma)$ in Proposition~\ref{prop:inverse} is positive, $G$-invariant and Aeppli harmonic. Hence $\partial\bar\partial\eta=0$. The preceding argument gives $d\eta=0$. Since $\gamma^n/\omega^n$ is constant, $*_g\gamma^{n-1}$ is closed. Proposition~\ref{prop:inverse} shows that $g$ is K\"ahler. For K\"ahler metrics, the K\"ahler identities give the equivalence of BC-formality and geometric formality. This proves both directions.

For a compact generalized flag manifold, the usual compact connected semisimple group acts transitively by holomorphic transformations \cite[\S\S\,2.1--2.2]{GNO}. Taking the product with the translation group of a complex torus gives the product case.
\end{proof}

\section{Special metrics, counterexamples and consequences}\label{sec:conclusions}
In a local coframe of $(1,0)$-form $(\theta^1,\ldots,\theta^n)$, the coefficient matrix of a real $(1,1)$-form $\eta$ is the Hermitian matrix $A=(A_{j\bar k})$ determined by $\eta=\ii\sum_{j,k}A_{j\bar k}\theta^j\wedge\overline{\theta^k}$. Positivity of $\eta$ means that $A$ is positive definite.

\begin{lemma}\label{lem:dualmetric}
Let $g$ be a BC-formal Hermitian metric with fundamental form $\omega$ on a compact K\"ahler manifold $X^n$. Fix a ray in the K\"ahler cone. Let $\alpha$ be the unique positive Bott--Chern harmonic form for $g$ whose class lies on that ray and which satisfies $\alpha^n=\omega^n$. If $A$ and $G$ are the coefficient matrices of $\alpha$ and $\omega$, respectively, and $B=GA^{-1}G$, let $\beta$ be the positive form with matrix $B$. Then
\begin{equation}\label{eq:dualpower}
\beta^n=\alpha^n=\omega^n,\qquad
*\alpha^{n-k}=\frac{(n-k)!}{k!}\beta^k,\qquad 0\leq k\leq n.
\end{equation}
Each $\beta^k$ is Aeppli harmonic for $g$ and satisfies $\partial\bar\partial\beta^k=0$.
\end{lemma}

\begin{proof}
By Theorem~\ref{thm:big}, each K\"ahler class has a positive harmonic representative. For a class $b$ on the chosen ray, \eqref{eq:det} gives that $H_g(b)^n/\omega^n$ is a positive constant. Hence $\alpha=\left(\int_X\omega^n\Big/\int_X b^n\right)^{1/n}H_g(b)$ is the unique representative on this ray with the required volume. At the point of calculation, choose a $g$-orthonormal coframe $(\theta^j)$ that diagonalizes $\alpha$, and set $\varepsilon_j=\ii\,\theta^j\wedge\overline{\theta^j}$. Then
\begin{equation}\label{eq:proof-diag}
\omega=\sum_j\varepsilon_j,\qquad
\alpha=\sum_j\lambda_j\varepsilon_j,
\end{equation}
where $\lambda_j$ are the eigenvalues of $\alpha$ relative to $\omega$. From $\alpha^n=\omega^n$ and \eqref{eq:proof-diag},
\begin{equation}\label{eq:proof-beta}
\prod_j\lambda_j=1,\qquad
\beta=\sum_j\lambda_j^{-1}\varepsilon_j.
\end{equation}
Expanding exterior powers in \eqref{eq:proof-diag} and \eqref{eq:proof-beta}, and applying the Hodge star, gives \eqref{eq:dualpower}. By BC-formality, each $\alpha^{n-k}$ is Bott--Chern harmonic. By the star duality in \eqref{eq:dualpower}, each $\beta^k$ is Aeppli harmonic, so $\partial\bar\partial\beta^k=0$.
\end{proof}

\begin{theorem}\label{thm:parameterN}
Let $M^n$ be compact K\"ahler with $n\geq1$ and Hodge numbers $h^{p,q}(M)=\delta_{pq}$. Hodge numbers $h^{p,q}(M)=\delta_{pq}$ for $0\le p,q\le n$, where $\delta_{pq}$ is the Kronecker delta. BC-formal Hermitian forms on $M$ are in bijection with positive real $(1,1)$-forms $\beta$ satisfying
\begin{equation}\label{eq:allpowers}
\partial\bar\partial\beta^k=0,\qquad 1\leq k\leq n-1.
\end{equation}
The Hermitian form corresponding to $\beta$ is K\"ahler exactly when $\beta$ is K\"ahler.
\end{theorem}
\begin{proof}
Fix a K\"ahler form $\kappa$ with class $[\kappa]$. Let $\beta$ satisfy \eqref{eq:allpowers}. Since $h^{1,1}=1$, the K\"ahler cone is the ray generated by $[\kappa]$. It contains exactly one class whose top self-intersection is $\int_M\beta^n$. The Calabi--Yau theorem \cite{Yau} gives a unique K\"ahler form $\alpha$ in that class $s[\kappa]$ with
\begin{equation}\label{eq:scalevol}
s=\left(\frac{\int_M\beta^n}{\int_M\kappa^n}\right)^{1/n},
\qquad
\alpha^n=\beta^n.
\end{equation}
In particular, $\alpha$ is independent of the choice of $\kappa$.

Let $A$ and $B$ be the coefficient matrices of $\alpha$ and $\beta$. Write $A^{1/2}$ and $(A^{-1/2}BA^{-1/2})^{1/2}$ for the positive square roots. Define $\omega$ using the matrix geometric mean of $A$ and $B$ \cite{LL}, whose formula is
\begin{equation}\label{eq:mean}
G=A^{1/2}\big(A^{-1/2}BA^{-1/2}\big)^{1/2}A^{1/2}.
\end{equation}
Let $G>0$. Then $GA^{-1}G=B$ is equivalent to $(A^{-1/2}GA^{-1/2})^2=A^{-1/2}BA^{-1/2}$. Taking the positive square root gives
\[
A^{-1/2}GA^{-1/2}=\big(A^{-1/2}BA^{-1/2}\big)^{1/2}.
\]
Thus \eqref{eq:mean} is the unique positive solution. Uniqueness makes the construction independent of the coframe. The positive square root depends smoothly on the matrix. Taking determinants gives
\[
\omega^n=\alpha^n=\beta^n.
\]

The pointwise star identity in \eqref{eq:dualpower} uses only $B=GA^{-1}G$ and the volume normalization. Thus, for the metric $g$ of $\omega$,
\[
*_g\alpha^j=\frac{j!}{(n-j)!}\,\beta^{n-j}\qquad(0\le j\le n).
\]
For $0<j<n$, \eqref{eq:allpowers} gives $\partial\bar\partial(*_g\alpha^j)=0$. For $j=0$, this follows by bidegree. For $j=n$, it follows from $\beta^0=1$. Since $d\alpha^j=0$, every $\alpha^j$ is Bott--Chern harmonic.

The Hodge number assumption and the $\partial\bar\partial$-lemma give one-dimensional Bott--Chern groups in bidegree $(j,j)$ and zero groups otherwise. Hence the nonzero powers $\alpha^j$ span the harmonic spaces. Their wedge products are harmonic. Thus $\omega$ is BC-formal.

Conversely, let $\omega$ be BC-formal. Lemma~\ref{lem:dualmetric} gives the inverse construction. Since $h^{1,1}=1$, the K\"ahler cone is one ray. Thus the lemma determines $\alpha$ and $\beta$ uniquely. By \eqref{eq:dualpower}, $\alpha^n=\beta^n$. Calabi--Yau recovers $\alpha$ in the class $s[\kappa]$, with $s$ as in \eqref{eq:scalevol}. Then \eqref{eq:mean} recovers $\omega$. Conversely, fix $\beta$. Let $\alpha$ be the form in \eqref{eq:scalevol}. Then $\alpha$ is harmonic for the constructed metric. Also, $\alpha$ has the required volume. By Lemma~\ref{lem:dualmetric}, we recover this same $\alpha$. Then we recover the original $B=GA^{-1}G$. Hence the two maps are inverse.

If $\omega$ is K\"ahler, it spans the real harmonic $(1,1)$-space. Positivity and the volume normalization give $\alpha=\omega$. Hence $\beta=\omega$. Conversely, if $\beta$ is K\"ahler, then $[\beta]=s[\kappa]$ by \eqref{eq:scalevol} and $h^{1,1}=1$. The equality $\alpha^n=\beta^n$ and Calabi--Yau uniqueness imply $\alpha=\beta$. Then \eqref{eq:mean} gives $\omega=\alpha$.
\end{proof}

The parametrization also detects BC(CN)-formality. It holds exactly when the eigenvalues of $\beta$ relative to $\alpha$ form a constant multiset. By \eqref{eq:proof-diag} and \eqref{eq:proof-beta}, these eigenvalues are $\lambda_j^{-2}$. Since all $\lambda_j>0$, \eqref{eq:norm} shows that this multiset is constant exactly when $|\alpha^k|_g$ is constant for every $k$. The powers of $\alpha$ span all nonzero Bott--Chern harmonic spaces. The parameter condition \eqref{eq:allpowers} appears in Guan and Li \cite{GL}. Chiose \cite[Theorem~2]{Ch} proved that it is equivalent to the volume identity.
\[
  \int_M(\beta+dd^c u)^n=\int_M\beta^n
  \quad\text{for every }u\in C^\infty(M,\mathbb R)
  \text{ with }\beta+dd^c u\ge0.
\]
This condition is imposed on the parameter $\beta$. The BC-formal metric is obtained from $\beta$ by \eqref{eq:mean}.

For $n\geq3$, condition \eqref{eq:allpowers} is equivalent to $\partial\bar\partial\beta=\partial\bar\partial\beta^2=0$, since the product rule gives
\[
\partial\bar\partial\beta^k=k\partial\bar\partial\beta\wedge\beta^{k-1}+k(k-1)\partial\beta\wedge\bar\partial\beta\wedge\beta^{k-2}\quad(k\geq2).
\]

\begin{proposition}\label{prop:parameter}
On a compact K\"ahler surface $S$ with $h^{1,0}=h^{2,0}=0$ and $h^{1,1}=1$, the correspondence in Theorem~\ref{thm:parameterN} is a bijection between Gauduchon forms $\beta$ and BC-formal Hermitian forms $\omega$. A Gauduchon form on a surface is a positive real $(1,1)$-form satisfying $\partial\bar\partial\beta=0$. The correspondence is
\begin{equation}\label{eq:construct}
\omega=\left(\frac{\alpha^2}{(\alpha+\beta)^2}\right)^{1/2}(\alpha+\beta),\qquad \alpha^2=\beta^2,
\end{equation}
where $\alpha$ is the K\"ahler form of volume determined by $\beta$ in Theorem~\ref{thm:parameterN}, and the quotient is the pointwise ratio of the two top-degree forms. To construct the inverse, let $\alpha$ be the positive Bott--Chern harmonic form for $\omega$ satisfying $\alpha^2=\omega^2$, and define $\beta=*_{\omega}\alpha$. The form $\omega$ is K\"ahler exactly when $\beta$ is K\"ahler.
\end{proposition}
\begin{proof}
The Hodge numbers give $h^{p,q}(S)=\delta_{pq}$, so Theorem~\ref{thm:parameterN} applies. On a surface, condition \eqref{eq:allpowers} reduces to the Gauduchon condition. Choose a diagonal frame. By \eqref{eq:dualpower},
\begin{equation}\label{eq:proof-surface-diag}
\alpha=\lambda_1\varepsilon_1+\lambda_2\varepsilon_2,\qquad
\beta=\lambda_2\varepsilon_1+\lambda_1\varepsilon_2,\qquad
\lambda_1\lambda_2=1.
\end{equation}
From \eqref{eq:proof-surface-diag} and $\omega=\varepsilon_1+\varepsilon_2$, we obtain $\alpha+\beta=(\lambda_1+\lambda_2)\omega$ and $\beta=*\alpha$. Applying the volume normalization to these identities yields \eqref{eq:construct}.
\end{proof}

\begin{proposition}\label{prop:cnSurface}
Under the assumptions of Proposition~\ref{prop:parameter}, a Hermitian metric is BC(CN)-formal if and only if it is K\"ahler, in which case it is ABC-formal.
\end{proposition}
\begin{proof}
For a BC(CN)-formal metric, let $\alpha$ be the normalized positive harmonic form of Proposition~\ref{prop:parameter}. Since
\begin{equation}\label{eq:eigen-const}
\lambda_1\lambda_2=1,\qquad
\lambda_1^2+\lambda_2^2=|\alpha|^2=\text{constant},
\end{equation}
the unordered pair $(\lambda_1,\lambda_2)$ is constant.

Assume the eigenvalues are distinct. Order them as $\lambda_1<\lambda_2$. Define the endomorphism $A$ by $\alpha(U,JV)=g(AU,V)$. For $i\ne j$, let $P_i=(A-\lambda_j\,\mathrm{id})/(\lambda_i-\lambda_j)$, Then $P_i$ is a projection. Its image is a smooth complex line bundle $L_i$. Hence $T=T^{1,0}S=L_1\oplus L_2$
as smooth complex bundles. The intersection form is $(a,b)\mapsto\int_S a\smile b$. The Hodge numbers give $b_1=0$, $b_2=1$ and $\chi_{\rm top}=3$. The K\"ahler class has positive square and spans $H^2(S;\mathbb R)$, so the intersection form is positive definite and $\operatorname{sign}(S)=1$. Applying the Hirzebruch signature theorem to $p_1(T_{\mathbb R}S)=c_1(T)^2-2c_2(T)$ and using the Euler class identity gives
\begin{equation}\label{eq:chernnums}
\int_S c_2(T^{1,0}S)=\chi_{\rm top}=3,\qquad
\int_S c_1(T^{1,0}S)^2=2\chi_{\rm top}+3\operatorname{sign}(S)=9.
\end{equation}
If $T^{1,0}S=L_1\oplus L_2$, then $c_1(T)=c_1(L_1)+c_1(L_2)$ and $c_2(T)=c_1(L_1)c_1(L_2)$. By \eqref{eq:chernnums},
\begin{equation}\label{eq:negative-square}
\int_S\big(c_1(L_1)-c_1(L_2)\big)^2
=\int_S(c_1(T)^2-4c_2(T))=-3.
\end{equation}
The class $c_1(L_1)-c_1(L_2)$ is real of degree two and its square is negative, contradicting positive definiteness. Hence $\lambda_1=\lambda_2$. From \eqref{eq:eigen-const}, $\lambda_1=\lambda_2=1$, so $\alpha=\omega$. Since $\alpha$ is Bott--Chern harmonic, $\omega$ is closed. Sferruzza uses the same Chern-number argument for Dolbeault formality \cite[Lemma 5 and Proposition 17]{S}.

If $\omega$ is K\"ahler, the parallel forms $1,\omega,\omega^2$ span the harmonic spaces and have constant norm, so the metric is BC(CN)-formal and ABC-formal.
\end{proof}

\begin{remark}\label{rem:gauduchon}
Under the hypotheses of Proposition~\ref{prop:parameter}, a BC-formal form $\omega$ is Gauduchon if and only if it is K\"ahler. Indeed, $\alpha+\beta$ is Gauduchon since $d\alpha=0$ and $\partial\bar\partial\beta=0$. By \eqref{eq:proof-surface-diag}, $\alpha+\beta=(\lambda_1+\lambda_2)\omega$. If $\omega$ is Gauduchon, uniqueness up to scale of the Gauduchon representative in a conformal class \cite{Gauduchon} forces $\lambda_1+\lambda_2$ to be constant. Since $\lambda_1\lambda_2=1$, $|\alpha|^2=(\lambda_1+\lambda_2)^2-2$ is also constant. The remaining nonzero Bott--Chern harmonic spaces are spanned by $1$ and $\omega^2$. Hence Proposition~\ref{prop:cnSurface} applies. The converse follows from $d\omega=0$.
\end{remark}

\begin{proof}[Proof of Theorem~\ref{thm:surfaceintro}, surface assertions]
By Propositions~\ref{prop:parameter} and~\ref{prop:cnSurface}, together with the implication from ABC-formality to BC(CN)-formality \cite[Proposition~6 and Remark~1]{ST}, we obtain the parametrization and equivalences. We adapt the Gauduchon perturbation employed for Dolbeault formality in \cite[Corollary~5]{S}. In this setting, the perturbation yields the parameter $\beta_t$. We then construct the BC-formal metric from $\beta_t$ by \eqref{eq:construct}. Take a K\"ahler form $\kappa$, a coordinate ball with holomorphic coordinates $(z_1,z_2)$, and a smooth cutoff $\chi$ supported in this ball and equal to $1$ on a smaller ball. Let $\gamma$ be the smooth $(0,1)$-form obtained by extending $\chi|z_2|^2d\bar z_1$ by zero. The form $\tau=\partial\gamma+\bar\partial\bar\gamma$ is real of type $(1,1)$ and satisfies $\partial\bar\partial\tau=0$. On the smaller ball where $\chi=1$, the $(1,2)$ part of $d\tau$ is $\bar\partial\partial\gamma=d\bar z_2\wedge dz_2\wedge d\bar z_1\ne0$. For small nonzero real $t$, define
\begin{equation}\label{eq:beta-t}
\beta_t=\kappa+t\tau.
\end{equation}
Then $\beta_t$ is positive and $\partial\bar\partial$-closed. By \eqref{eq:beta-t} and $d\kappa=0$, $d\beta_t=t\,d\tau\neq0$, so $\beta_t$ is non-K\"ahler. Proposition~\ref{prop:parameter} yields a non-K\"ahler BC-formal metric $\omega_t$ associated with $\beta_t$. By Proposition~\ref{prop:cnSurface}, $\omega_t$ does not satisfy the constant-norm condition.

The construction applies to $\mathbb P^2$ and to fake projective planes. Sferruzza treats Dolbeault formality on these surfaces in \cite[Corollary 5]{S}.
\end{proof}

\begin{theorem}\label{thm:indecomp}
Let $M\in\mathcal C$ be compact. If $T^{1,0}M$ is indecomposable as a smooth complex vector bundle, then every BC(CN)-formal Hermitian metric on $M$ is K\"ahler and ABC-formal.
\end{theorem}
\begin{proof}
Let $g$ be BC(CN)-formal. Let $\alpha$ be the Bott--Chern harmonic representative of a big class. By Theorem~\ref{thm:big}, $\alpha>0$. Hence each $\alpha^k$ is harmonic and has constant norm. By \eqref{eq:norm}, the multiset of positive eigenvalues $\lambda_1,\ldots,\lambda_n$ of $\alpha$ relative to $g$ is constant.

If the $\lambda_i$ are not all equal, let $E_\lambda\subset T^{1,0}M$ be the eigensubbundle for each distinct eigenvalue $\lambda$. Writing $A$ for the Hermitian endomorphism determined by $\alpha$ relative to $\omega$, the orthogonal projection onto $E_\lambda$ is $\prod_{\mu\ne\lambda}(A-\mu\,\mathrm{id})/(\lambda-\mu)$, where $\mu$ runs over the other distinct eigenvalues; it is smooth of constant rank, so $E_\lambda$ is a smooth subbundle. Then $T^{1,0}M=\bigoplus_\lambda E_\lambda$, contradicting indecomposability. Hence all $\lambda_i$ coincide, so $\alpha=\lambda\omega$ for a positive constant $\lambda$. Since $\alpha$ is Bott--Chern harmonic, $\partial\alpha=\bar\partial\alpha=0$, so $d\alpha=0$ and $d\omega=0$. Therefore $g$ is K\"ahler. If $g$ is K\"ahler, the K\"ahler identities identify BC-formality, Riemannian geometric formality and ABC-formality.
\end{proof}

\begin{corollary}\label{cor:projective-rigidity}
On $\mathbb P^n$ a Hermitian metric is ABC-formal if and only if it is K\"ahler. For $n=1$ and for every positive even $n$, these conditions are also equivalent to BC(CN)-formality.
\end{corollary}
\begin{proof}
By Theorem~\ref{thm:main}, ABC-formality implies the K\"ahler condition for every $n$. If $n=1$, every Hermitian metric is K\"ahler. Let $n$ be positive and even. Glover, Homer and Stong \cite[Theorem~1.1(ii)]{GHS} show that $T^{1,0}\mathbb P^n$ is indecomposable as a smooth complex bundle. By Theorem~\ref{thm:indecomp}, BC(CN)-formality implies the K\"ahler condition.

Let $g$ be a K\"ahler metric on $\mathbb P^n$ with fundamental form $\omega$. Since $g$ is K\"ahler, $\nabla\omega=0$. Hence every $\omega^k$ is parallel. Hence $|\omega^k|$ is constant. The powers $\omega^k$ span the harmonic algebra. Hence this algebra has constant norms. By the K\"ahler identities,
\begin{equation}\label{eq:kahler-identities}
\Delta_d=2\Delta_\partial=2\Delta_{\bar\partial},
\qquad
\mathcal H_{BC}^{\bullet,\bullet}
=
\mathcal H_A^{\bullet,\bullet}
=
\mathcal H_{\mathrm{dR}}^{\bullet,\bullet}.
\end{equation}
By \eqref{eq:kahler-identities}, the harmonic algebra is the de Rham harmonic algebra. The exterior product is closed on this algebra. Therefore $g$ is BC(CN)-formal and ABC-formal.
\end{proof}
When $n\ge3$ is odd, $T^{1,0}\mathbb P^n$ admits a smooth splitting into summands of ranks $1$ and $n-1$ \cite[Theorem~1.1(ii)]{GHS}. Hence the indecomposability argument yields no conclusion in these dimensions.

\begin{proposition}\label{prop:product}
Let $M$ be a compact K\"ahler manifold with a BC-formal Hermitian metric $g_M$, and let $N$ be a compact K\"ahler manifold with a geometrically formal K\"ahler metric $g_N$. The product metric $g_M\oplus g_N=\pi_M^*g_M+\pi_N^*g_N$ is BC-formal. It fails BC(CN)-formality whenever $g_M$ does.
\end{proposition}
\begin{proof}
Let $\pi_M:M\times N\to M$ and $\pi_N:M\times N\to N$ be the projections. Let $u\in{H}_{BC}^{p,q}(M,g_M)$. Let $v$ be a de Rham harmonic form of type $(r,s)$ on $(N,g_N)$. Since $g_N$ is K\"ahler, the K\"ahler identities give $\partial v=\bar\partial v=\partial_N^*v=\bar\partial_N^*v=0$. Hence
\[
\partial(\pi_M^*u\wedge\pi_N^*v)=0,
\qquad
\bar\partial(\pi_M^*u\wedge\pi_N^*v)=0.
\]
Write $u\boxtimes v=\pi_M^*u\wedge\pi_N^*v$. For $D=\partial$ or $\bar\partial$, the product metric and the graded Leibniz rule give
\[
D^*(u\boxtimes v)=(D_M^*u)\boxtimes v+(-1)^{p+q}u\boxtimes(D_N^*v).
\]
Apply this first to $\partial^*$, then to $\bar\partial^*$. Since $\partial_N^*v=\bar\partial_N^*v=0$,
\[
(\partial\bar\partial)^*(u\boxtimes v)
=(\bar\partial_M^*\partial_M^*u)\boxtimes v=0.
\]
Together with closedness, this gives
\begin{equation}\label{eq:product-BC-harmonic}
\pi_M^*u\wedge\pi_N^*v\in{H}_{BC}^{p+r,q+s}(M\times N,g_M\oplus g_N).
\end{equation}
The K\"unneth isomorphism
\[
\bigoplus_{a+b=k}H_{\mathrm{dR}}^a(M;\mathbb C)\otimes H_{\mathrm{dR}}^b(N;\mathbb C)
\xrightarrow{\ \sim\ }H_{\mathrm{dR}}^k(M\times N;\mathbb C)
\]
sends $[u]\otimes[v]$ to $[u\boxtimes v]$. Both manifolds admit K\"ahler metrics. Thus the Hodge decompositions on cohomology respect this product by bidegree. This step uses only the K\"ahler property of the manifolds. It allows $g_M$ to be non-K\"ahler. By the $\partial\bar\partial$-lemma, the external products of basis classes form a basis of Bott--Chern cohomology on $M\times N$. By \eqref{eq:product-BC-harmonic}, these products of representatives are already harmonic. Wedge closure on the two factors gives wedge closure on the product.

If a Bott--Chern harmonic form $u$ on $M$ has nonconstant norm, then by \eqref{eq:product-BC-harmonic} its pullback $\pi_M^*u$ is Bott--Chern harmonic. Moreover, $|\pi_M^*u|(x,y)=|u|(x)$, which is nonconstant. Therefore the product metric is not BC(CN)-formal.

Conversely, assume $g_M$ is BC(CN)-formal. By polarization, any two Bott--Chern harmonic forms of the same bidegree on $M$ have constant pointwise inner product. The same holds on $N$ by geometric formality: the product of a harmonic form and the Hodge star of the conjugate of another harmonic form is harmonic. Pointwise inner products of external products factor. Terms of different bidegrees in either factor are orthogonal. Hence every linear combination of basis products of fixed total bidegree has constant norm.
\end{proof}

\begin{proof}[Completion of the proof of Theorem~\ref{thm:surfaceintro}]
The surface construction gives $n=2$. Let $n>2$. Let $M=\mathbb P^2$ carry the metric $g_M$ constructed above, and let $N=\mathbb P^{n-2}$ carry the Fubini--Study metric $g_N$. In affine coordinates $z=(z_1,\dots,z_{n-2})$,
\[
\omega_N=dd^c\log\Bigl(1+\sum_{j=1}^{n-2}|z_j|^2\Bigr).
\]
Since $g_N$ is K\"ahler, $\nabla\omega_N=0$, so every power $\omega_N^k$ is parallel and has constant norm. These powers span the harmonic algebra of $N$. By Proposition~\ref{prop:product}, the product metric $g_M\oplus g_N$ is BC-formal and not BC(CN)-formal. The metric $g_M$ is non-K\"ahler, so $d\omega_M\neq0$. If $g_M\oplus g_N$ were K\"ahler, then $0=d(\pi_M^*\omega_M+\pi_N^*\omega_N)$; restricting to $M\times\{y_0\}$ gives $d\omega_M=0$, a contradiction. Hence $g_M\oplus g_N$ is non-K\"ahler.
\end{proof}

Hermitian metrics $g$ and $\widetilde g$ on the same complex manifold are globally conformal if $\widetilde g=e^fg$ for a smooth real function $f$. They are homothetic if $f$ is constant.

The middle-degree argument is the Bott--Chern counterpart of the de Rham argument due to Ornea and Pilca \cite[Proposition~2.4]{OP}. For the Dolbeault analogue on compact K\"ahler surfaces, see \cite[Proposition~19]{S}. Set $\mathcal H^n_{BC}(M,g)=\bigoplus_{p+q=n} H_{BC}^{p,q}(M,g)$.

\begin{proposition}\label{prop:conf}
Let $M$ be a compact complex $n$-fold. Suppose that for some $p+q=n$ the integration pairing
\[
H_{BC}^{p,q}(M)\times H_{BC}^{n-p,n-q}(M)\longrightarrow\mathbb C,
\qquad ([u],[v])\longmapsto\int_M u\wedge v
\]
is not identically zero. If $g$ and $\widetilde g=e^f g$ are BC-formal, then $f$ is constant. This holds if $M$ satisfies the $\partial\bar\partial$-lemma and $b_n(M)>0$. In Fujiki's class $\mathcal C$, it holds if $b_n(M)>0$ or if $n$ is even.
\end{proposition}
\begin{proof}
On $k$-forms, $*_{\widetilde g}=e^{(n-k)f}*_g$. In degree $n$, the two Hodge stars coincide. By the characterization $du=0$ and $\partial\bar\partial(*u)=0$ in Section~\ref{sec:prelim},
\begin{equation}\label{eq:middle-harmonic}
\mathcal H^n_{BC}(M,g)=\mathcal H^n_{BC}(M,\widetilde g).
\end{equation}

Choose two classes with nonzero pairing. Let $u$ and $v$ be their Bott--Chern harmonic representatives for $g$. Then $u$ and $v$ have total degree $n$, and $\int_M u\wedge v\ne0$. By \eqref{eq:middle-harmonic}, $u$ and $v$ are also Bott--Chern harmonic for $\widetilde g$. By BC-formality, $u\wedge v$ is Bott--Chern harmonic of bidegree $(n,n)$. Hence
\[
u\wedge v=c\,dv_g=\widetilde c\,dv_{\widetilde g},
\qquad c,\widetilde c\ne0.
\]
Since $\widetilde g=e^f g$, $dv_{\widetilde g}=e^{nf}dv_g$. Therefore $e^{nf}=c/\widetilde c$. Thus $e^{nf}$ is constant. Hence $f$ is constant.

If the $\partial\bar\partial$-lemma holds and $b_n(M)>0$, then $H_{BC}^{\bullet,\bullet}(M)$ has a nonzero group of total degree $n$. By Lemma~\ref{lem:eval}, the integration pairing with the complementary group is perfect. Hence the pairing is nonzero, and the first part applies.

If $M\in\mathcal C$, then $M$ satisfies the $\partial\bar\partial$-lemma. Thus the case $b_n(M)>0$ is covered by the preceding argument. If $n$ is even and $g$ is BC-formal, Theorem~\ref{thm:big} makes $M$ K\"ahler. The middle power of a K\"ahler form pairs positively with itself. Hence the pairing is nonzero, and the first part applies.
\end{proof}

\begin{theorem}\label{cor:confk}
Let $M^n$ be compact K\"ahler with $n\geq2$, and let $g$ be a Hermitian metric globally conformal to a K\"ahler metric $g_0$ with K\"ahler form $\kappa$. If the Bott--Chern harmonic representative $\alpha$ of $[\kappa]$ has harmonic top power $\alpha^n$, then $g$ is homothetic to $g_0$. Hence, for $n\ge2$, any BC-formal metric globally conformal to a K\"ahler metric must be a constant multiple of that K\"ahler metric.
\end{theorem}
\begin{proof}
Write $g=e^f g_0$. Rescale $g$ by a constant so that
\begin{equation}\label{eq:vol-normalized}
V:=\int_Mdv_g=\int_Mdv_{g_0}.
\end{equation}
Constant rescaling preserves Bott--Chern harmonicity. Write $\omega=e^f\kappa$ for the fundamental form of the normalized metric. Since $\alpha^n$ is Bott--Chern harmonic, Lemma~\ref{lem:top} gives $\alpha^n=C\,dv_g$. The cohomology identity and \eqref{eq:vol-normalized} give $CV=\int_M\alpha^n=\int_M\kappa^n=n!V$. Therefore $\alpha^n=\omega^n$, so $\alpha$ is nondegenerate everywhere. Write $\alpha=\kappa+\ii\partial\bar\partial\varphi$ for a smooth real function $\varphi$. At a minimum of $\varphi$, the complex Hessian is semipositive, so $\alpha$ is positive there. Since its inertia is constant on the connected manifold $M$, $\alpha>0$ everywhere.

Let $\lambda_j$ be the eigenvalues of $\alpha$ relative to $g$. Then
\begin{equation}\label{eq:eigen-product}
\prod_j\lambda_j=1.
\end{equation}
Applying the arithmetic--geometric mean inequality to the positive numbers $\lambda_j^2$ gives 
\begin{equation}\label{eq:amgm}
|\alpha|_g^2=\sum_j\lambda_j^2\ge n,
\end{equation}
with equality precisely when $|\lambda_j|=1$ for every $j$. The minimizing property of $\alpha$ in its Bott--Chern class gives
\begin{equation}\label{eq:l2-chain}
nV
\le\int_M|\alpha|_g^2dv_g
\le\int_M|\kappa|_g^2dv_g
=n\int_Me^{(n-2)f}dv_{g_0}
\le nV.
\end{equation}
Here $|\kappa|_g^2=ne^{-2f}$ and $dv_g=e^{nf}dv_{g_0}$. The last inequality follows from Jensen's inequality applied to the concave function $t\mapsto t^{(n-2)/n}$ on $t>0$, using
\begin{equation}\label{eq:jensen-average}
\frac1V\int_Me^{nf}dv_{g_0}=1.
\end{equation}
For $n=2$, the integrand is $1$, and the last inequality is an equality.

All inequalities in \eqref{eq:l2-chain} are equalities. Hence $\|\kappa\|_{L^2(g)}=\|\alpha\|_{L^2(g)}$. By the orthogonality in Section~\ref{sec:prelim},
\[
\|\kappa-\alpha\|_{L^2(g)}^2
=\|\kappa\|_{L^2(g)}^2-\|\alpha\|_{L^2(g)}^2=0.
\]
Thus $\alpha=\kappa$. Then $\kappa^n=\alpha^n=\omega^n=e^{nf}\kappa^n$. After normalization, $\kappa^n\ne0$. Hence $f=0$. Undo the rescaling. This proves the claim.
\end{proof}
The dimension restriction is necessary. On a compact complex curve, the top-power condition holds automatically. Moreover, every conformal rescaling of a K\"ahler metric is again K\"ahler.

\end{document}